\documentclass[11pt]{article}
\usepackage[T1]{fontenc}

\usepackage{lmodern}
\usepackage{amsmath,amssymb,amsthm,mathtools}
\usepackage[margin=0.95in]{geometry}
\usepackage{microtype,booktabs,array,longtable,tabularx,enumitem}
\usepackage{graphicx,xcolor}
\definecolor{linkink}{RGB}{23,63,97}
\usepackage[colorlinks=true,linkcolor=linkink,citecolor=linkink,urlcolor=linkink]{hyperref}
\hypersetup{
  pdftitle={Grothendieck pairs, profinite rigidity and splitting epimorphisms},
  pdfauthor={},
  bookmarksnumbered=true
}
\setlist{itemsep=3pt,topsep=5pt}
\numberwithin{equation}{section}

\newtheorem{theorem}{Theorem}[section]
\newtheorem{proposition}[theorem]{Proposition}
\newtheorem{lemma}[theorem]{Lemma}
\newtheorem{corollary}[theorem]{Corollary}

\newtheorem*{theorem*}{Theorem}
\newtheorem*{proposition*}{Proposition}
\newtheorem*{lemma*}{Lemma}
\newtheorem*{corollary*}{Corollary}
\theoremstyle{definition}
\newtheorem{definition}[theorem]{Definition}

\theoremstyle{remark}

\newtheorem*{remark*}{Remark}

\newcommand{\F}{\mathbb F}
\newcommand{\Z}{\mathbb Z}
\newcommand{\Q}{\mathbb Q}

\newcommand{\Zp}{\mathbb Z_p}

\newcommand{\Tr}{\operatorname{Tr}}

\newcommand{\Nrd}{\operatorname{Nrd}}
\newcommand{\SL}{\operatorname{SL}}
\newcommand{\GL}{\operatorname{GL}}
\newcommand{\PGL}{\operatorname{PGL}}

\newcommand{\gr}{\operatorname{gr}}

\newcommand{\ab}{\mathrm{ab}}
\newcommand{\cts}{\mathrm{cts}}

\newcommand{\Aut}{\operatorname{Aut}}

\newcommand{\Hom}{\operatorname{Hom}}

\newcommand{\im}{\operatorname{im}}

\newcommand{\cd}{\operatorname{cd}}

\newcommand{\normal}[1]{\langle\!\langle #1\rangle\!\rangle}

\title{Grothendieck pairs, profinite rigidity\\and splitting epimorphisms}
\author{Olga Kharlampovich and Alina Vdovina}
\date{22 December 2026}
\begin{document}
\maketitle
\begin{abstract}
We construct finite- and infinite-index pro-$p$ Grothendieck
pairs among arithmetic lattices. Some pairs have identical finite
$p$-group quotients but different cohomological dimensions.
Others yield the conjectured comparison of graded quotients for
the Peyerimhoff--Vdovina group. We prove that profinite
commensurability determines the lattice within each canonical
higher-rank Hurwitz family. We also prove a pro-p analogue of Poincare Conjecture,
solved by Perelman.
\end{abstract}

\section{Introduction}\label{sec:introduction}

What can the finite quotients of an arithmetic lattice tell us about
the space on which it acts? For the canonical higher-rank quaternionic lattices
arising from the Hurwitz order, the profinite completion recovers
the primes indexing the tree factors. For their analogues over
$\F_q(t)$, the finite $p$-group quotients alone can fail to detect
even the number of factors, where $p$ is the characteristic of
$\F_q$.

This phenomenon occurs along natural subgroup inclusions. For example,
over $\F_5$ we obtain a chain of torsion-free finitely presented
lattices
\[
 \Gamma_{\{1,2\}} \ <\ \Gamma_{\{1,2,3\}} \ <\ \Gamma_{\F_5^\times}
\]
acting on products of two, three and four $6$-regular trees.
Their cohomological dimensions are $2,3,4$ and their Euler
characteristics are $4,-8,16$. Each inclusion has infinite index,
yet every homomorphism from the smaller group to a finite $5$-group
extends uniquely to the larger group. Their full profinite
completions are pairwise nonisomorphic.

\paragraph{Grothendieck pairs.}
Write $\widehat G$ and $\widehat G_p$ for the profinite and pro-$p$
completions, respectively. Isomorphisms of completions are
topological. Grothendieck \cite{Grothendieck} asked whether a homomorphism of finitely
presented residually finite groups inducing an isomorphism of
profinite completions must itself be an isomorphism.
Bridson and Grunewald \cite{BridsonGrunewald2004} constructed
infinite-index counterexamples with both groups finitely presented.
For the relation between profinite rigidity and rigidity under
inclusions see Jaikin-Zapirain and Lubotzky \cite{JaikinLubotzky}.
\begin{definition}\label{def:prop-grothendieck-pair}
A proper inclusion $i:L\hookrightarrow G$ of finitely generated
residually $p$ groups is a \emph{pro-$p$ Grothendieck pair} if
$\widehat{\imath}_p:\widehat L_p\to\widehat G_p$ is an isomorphism.
For a \emph{full profinite Grothendieck pair} we require residual
finiteness and an isomorphism $\widehat{\imath}:\widehat L\to\widehat G$.
\end{definition}

The full profinite completion detects every proper finite-index
inclusion through the action on cosets. At a fixed prime both
finite- and infinite-index pairs occur in our examples.

\paragraph{The Hurwitz family.}
The canonical Hurwitz lattices are indexed by finite sets $\Sigma$
of odd primes. Section~\ref{sec:hurwitz-prop-completions} studies
their ramified completion maps and applies the arithmetic invariants
of Aka and Kammeyer \cite{Aka2012,Kammeyer2021}. Within either
canonical family with $|\Sigma|\ge2$, the existence of isomorphic
open subgroups of the profinite completions already forces equality
of the prime sets and hence isomorphism of the lattices
(Corollary~\ref{cor:canonical-hurwitz-rigidity}).

\paragraph{Quaternionic lattices in odd characteristic.}
For $q=p^f$ the natural map to the ramified group $U(q)$ realizes
the pro-$p$ completion exactly when the fourth lower exponent-$p$
quotient has order $q^6$ (Theorem~\ref{thm:odd-depth-four}).
We prove this identification for all higher-rank lattices in the
standard family over the odd prime fields through $31$. The
successive ranks alternate between two and one. Properly nested
sets of tree factors give the infinite-index pairs of
Theorem~\ref{thm:prop-grothendieck-pairs}. Each added factor is
detected by a quotient of order two. Over $\F_5$ we obtain exactly
four full profinite classes (Theorem~\ref{thm:q5-relative-full-rigidity}).

\paragraph{Triangle lattices and finite width.}
For the Cartwright--Mantero--Steger--Zappa (CMSZ) trace groups over
$\F_q$ with $p\ne3$, the type-preserving subgroup of index three
induces an isomorphism of pro-$p$ completions
(Theorem~\ref{pv:thm:types}). In the Peyerimhoff--Vdovina group $G$
we obtain a pro-$2$ Grothendieck pair
$\gamma_i(G)<\lambda_i^{(2)}(G)$ for every $i\ge2$.
Section~\ref{pv:section} proves the graded comparison proposed in
\cite[Conjecture~1]{PV}, determines the congruence ranks and
constructs class-three quotients of order $q^8$ for the trace groups.

\paragraph{Madrid Problem 35.}
The question in \cite[p.~4, Problem~35]{MadridWorkshop} concerns
surjections from the pro-$p$ completion of a closed orientable
surface group of genus $g$ onto the product of two free pro-$p$
groups of rank $g$. For $g\ge1$ we prove that the orbits under
source automorphisms are parametrized by $\PGL_g(\Z_p)$.
Thus the answer to the transitivity question is affirmative
exactly in genus one. Allowing automorphisms of one target
factor gives a single orbit in every genus.
For $g\ge3$ the same marked classification holds for the completed
targets arising from infinitely many full profinite Grothendieck
pairs of Bridson and Grunewald
(Corollary~\ref{split:grothendieck-targets}).

\paragraph{Related work.}
 Recent rigidity results include those of Morales \cite{Morales2024}
for free and surface groups, of Jaikin-Zapirain and Morales
\cite{JaikinMorales} for surface groups, and of Bridson and Piwek
\cite{BridsonPiwek} for free-by-cyclic groups with nontrivial centre.
Goel \cite{Goel,GoelSurface} has announced proofs of Remeslennikov's
conjecture on the recognition of free groups by their finite quotients
and of the analogous assertion for closed surface groups.
Ionin, Ivanov, Kuzminskiy and Mikhailov \cite{IIKM2026} and Tursunbaev and Ingatev \cite{TI} prove the
strong parafree conjecture and compute the integral cohomological
dimension and second integral homology of the inverse limit of
the lower central quotients of a nonabelian free group.
Lubotzky and Shusterman \cite{LS2026} prove that nonabelian free
pro-$p$ groups admit no faithful two-dimensional representation
over a commutative ring with identity.
These results provide historical and mathematical context only. None of our proofs depends on their results.

In particular, our results are independent of   \cite{Goel,GoelSurface} announced proofs and the recent papers of  \cite{IIKM2026} , \cite{TI}, \cite{LS2026}.

\section{Completion maps and subgroup inclusions}\label{sec:completion}
We use $[x,y]=x^{-1}y^{-1}xy$ and the zero-based series
\[
 \gamma_0(G)=\lambda_0^{(p)}(G)=G,\qquad
 \gamma_{i+1}=[\gamma_i,G],\qquad
 \lambda_{i+1}^{(p)}=[\lambda_i^{(p)},G](\lambda_i^{(p)})^p.
\]
We omit $(p)$ when the prime is clear. In one-based notation
$C_m(G)=\gamma_{m-1}(G)$, while $C_m$ alone denotes a cyclic
group of order $m$. In profinite groups we take closed generated
subgroups and continuous homomorphisms. By pronilpotent completion
here we mean the inverse limit over finite nilpotent quotients.

\subsection{Finite quotients and filtrations}

Let $\iota:\Gamma\to H$ have dense image, where $\Gamma$ is
finitely generated and $H$ is pro-$p$. Let $(H_n)_{n\ge0}$ be
a descending basis of open normal subgroups of $H$, with $H_0=H$,
and put $N_n=\iota^{-1}(H_n)$.

\begin{proposition}[Completion and congruence quotients]
\label{prop:completion-comparison}

The natural epimorphism $\widehat\iota:\widehat\Gamma_p\to H$ has
kernel $\mathcal C_p(\Gamma,H)=\bigcap_n\overline{N_n}$. It is
an isomorphism precisely when the $N_n$ are cofinal among the
normal subgroups of $p$-power index in $\Gamma$, equivalently
when every map to a finite $p$-group factors through some
$\Gamma/N_n$. For $P=\widehat\Gamma_p$ one always has
\begin{equation}\label{eq:odd-closure-lambda}
 \overline{\lambda_j(\Gamma)}=\lambda_j(P),\qquad
 \Gamma/\lambda_j(\Gamma)\xrightarrow{\sim}P/\lambda_j(P).
\end{equation}
In particular, if $\widehat\iota$ is an isomorphism, then
$\lambda_j(\Gamma)=\iota^{-1}(\lambda_j(H))$.
\end{proposition}
\begin{proof}
Density gives $\Gamma/N_n\simeq H/H_n$ and
$\widehat\iota^{-1}(H_n)=\overline{N_n}$. The first assertions
follow by taking inverse limits \cite{RibesZalesskii}.
If $\lambda_j(\Gamma)$ has finite $p$-power index, it is
finitely generated. Its commutators and $p$th powers lie in
$\lambda_{j+1}(\Gamma)$, so the next index is again a finite
power of $p$. Induction starts at $j=0$. Thus $\lambda_j(\Gamma)$ is
pro-$p$ closed. The equality of closures follows by continuity of
commutators and powers, giving \eqref{eq:odd-closure-lambda}.
\end{proof}

\begin{corollary}\label{cor:grothendieck-finite-p-data}
For any pro-$p$ Grothendieck pair $L<G$ and finite $p$-group $Q$,
restriction is a bijection $\Hom(G,Q)\to\Hom(L,Q)$ preserving
images. Moreover,
\[
 L/\lambda_j(L)\xrightarrow{\sim}G/\lambda_j(G),\qquad
 \lambda_j(L)=L\cap\lambda_j(G).
\]
\end{corollary}
\begin{proof}
Maps to $Q$ extend uniquely to the common completion. Density
preserves their images. Apply \eqref{eq:odd-closure-lambda} to
both groups.
\end{proof}

\begin{lemma}[Passage to open subgroups]\label{lem:open-pair}
If $L\hookrightarrow G$ induces an isomorphism of pro-$p$ completions
and $V\lhd G$ has finite $p$-power index, then
$L\cap V\hookrightarrow V$ also induces an isomorphism of
pro-$p$ completions.
\end{lemma}
\begin{proof}
The pro-$p$ topology of $V$ is induced by $G$. Intersecting all
$G$-conjugates of a normal subgroup of $p$-power index in $V$
gives a normal subgroup of $p$-power index in $G$. The same holds
for $L\cap V$ in $L$. Both completions therefore identify with
the kernel of $\widehat G_p\to G/V$.
\end{proof}

\subsection{Covers of degree prime to \texorpdfstring{$p$}{p}}
\begin{lemma}\label{lem:cyclic-cover}
Let $L\lhd G$ with $D=G/L$ finite of order prime to $p$.
Inclusion induces an isomorphism $\widehat L_p\to\widehat G_p$
if and only if $D$ acts trivially on $H_1(L,\F_p)$.
\end{lemma}
\begin{proof}
Necessity follows because every character $L\to\F_p$ then
extends to $G$. Conversely $L$ maps onto every finite $p$-group
quotient of $G$. Given a normal subgroup of $p$-power index in
$L$, pass to its core $N$ in $G$, still of $p$-power index in $L$.
For $P=L/N$, Schur--Zassenhaus gives $G/N=P\rtimes D$.
The complement acts trivially on $P/\Phi(P)$, a quotient of
$H_1(L,\F_p)$. The kernel of $\Aut(P)\to\Aut(P/\Phi(P))$
is a $p$-group, since it acts freely on the lifts of a basis,
a set of $p$-power cardinality by the Burnside basis theorem.
Hence the complement centralizes $P$. Projection onto $P$
extends $L\to P$ to $G$, proving injectivity on completions.
\end{proof}

For abelian $D$ this criterion can be checked on the presentation
complex. Over $k=\overline{\F}_p$ the deck action on the
$D$-cover is semisimple since $p\nmid |D|$. In the eigenspace for a character
$\theta:D\to k^\times$, a cochain takes the value
$\theta(d)f(x)$ on the lift of a generator $x$ starting at $d$.
For a relator $w=x_1\cdots x_m$ in letters and their inverses,
the cocycle condition is
\begin{equation}\label{eq:cover-cocycle}
 \sum_{j=1}^m\theta(\overline{x_1\cdots x_{j-1}})f(x_j)=0,\qquad
 f(x^{-1})=-\theta(\bar x)^{-1}f(x).
\end{equation}
Here bars denote images in $D$. The coboundaries have
$f(x)=c(\theta(\bar x)-1)$, by evaluating a vertex cochain
$d\mapsto c\theta(d)$. Thus by duality it suffices to show that
for every nontrivial $\theta$ all solutions are coboundaries.

\section{The rational Hurwitz family}\label{sec:hurwitz-prop-completions}
We follow the quaternionic constructions in
\cite[Sections~4.3 and~5.1]{KV2020} and the two canonical choices
of generators in \cite[Section~3]{RSV}. For the Hamilton algebra
$D=(-1,-1)_{\Q}$, its Hurwitz maximal order $\mathcal O$ and a
finite nonempty set $\Sigma$ of odd primes, write $\Gamma_\Sigma$
and $\Gamma'_\Sigma$ for the unprimed and primed groups. The tree
at $\ell\in\Sigma$ has valency $\ell+1$. We first treat the
unprimed group at the ramified prime.
\subsection{The ramified filtration}

At the ramified place $2$, put $D_2=D\otimes\mathbb Q_2$, let
$\mathcal O_2$ be its maximal order, and write
$\mathfrak m=\pi\mathcal O_2$, where $\pi=i-j$ and $\pi^2=-2$.
Set
\[
 P_m=\operatorname{im}\bigl(1+\mathfrak m^m
          \longrightarrow D_2^\times/\mathbb Q_2^\times\bigr)
 \quad(m\ge1).
\]
For each odd prime $\ell\in\Sigma$, let $A_\ell$ consist of the
elements of $\mathcal O$ of norm $\ell$ whose projective image
lies in $P_2$. The unprimed group is generated by the images of
the $A_\ell$. For the primed group replace $A_\ell$ by $A_\ell i$
when $\ell\equiv3\bmod4$ and keep it otherwise
\cite[Sections~3.3--3.6]{RSV}. Thus $\Gamma_\Sigma\subseteq P_2$.
Its closure $H_\Sigma$ is therefore pro-$2$, and
Proposition~\ref{prop:completion-comparison} gives
\begin{equation}\label{eq:hurwitz-pro2-comparison}
 1\longrightarrow\mathcal C_2(\Gamma_\Sigma,H_\Sigma)
 \longrightarrow\widehat{\Gamma_\Sigma}_2
 \longrightarrow H_\Sigma\longrightarrow1.
\end{equation}
For $\Gamma_{\Sigma,m}=\Gamma_\Sigma\cap P_m$, the corresponding
completion map is onto $H_\Sigma\cap P_m$ because $P_m$ is
open and hence $\Gamma_{\Sigma,m}$ is dense in that intersection.

\begin{proposition}[Norm quotients and the ramified filtration]
\label{prop:hurwitz-pro2-structure}
The full pro-$2$ completion $\widehat{\Gamma_\Sigma}_2$ has a
continuous quotient $C_2^{|\Sigma|}$ induced by the reduced norm.
For $m\ge3$ and $n\ge0$,
\[
 \lambda_n^{(2)}(P_m)=P_{m+2n},\qquad
 P_{m+2n}/P_{m+2n+2}\cong C_2^3.
\]
The group $P_3$ is uniform of dimension three. Every closed
subgroup of $P_3$ can be generated topologically by three elements
and every closed subgroup of $P_2$ by four.
\end{proposition}
\begin{proof}
Reduced norm is well defined on projective elements modulo
rational squares. The standard generators in the colour indexed
by $\ell\in\Sigma$ have norm $\ell$. Distinct prime squareclasses
are independent, so reduced norm gives
$\Gamma_\Sigma\twoheadrightarrow C_2^{|\Sigma|}$ and extends
to the full pro-$2$ completion.

The residue field of $\mathcal O_2$ is $\mathbb F_4$.
The dimensions of $P_a/P_{a+1}$ over $\mathbb F_2$ are two for
odd $a$ and one for even $a$. In even degree one quotients by
the scalar line. For $m\ge3$, logarithm and exponential identify
$1+\mathfrak m^m$ with $\mathfrak m^m$. Modulo scalar logarithms,
multiplication by $2$ carries the depth-$m$ lattice onto the
depth-$(m+2)$ lattice. Thus $P_m^2=P_{m+2}$. Together with
$[P_a,P_b]\subseteq P_{a+b}$, this gives
$\lambda_n^{(2)}(P_m)=P_{m+2n}$. Two consecutive residue dimensions
add to three, and the resulting quotient has exponent two.

For $P_3$, the possible degree-six commutator coefficient is
$a\sigma(b)-b\sigma(a)$, where $\sigma$ is Frobenius on
$\mathbb F_4$. It lies in the scalar line and vanishes projectively.
Hence $[P_3,P_3]\subseteq P_7=P_3^4$. The logarithm also shows
that $P_3$ is torsion-free. Since $[P_3:P_3^2]=2^3$, it is
uniform of dimension three. The subgroup-rank theorem for powerful
pro-$p$ groups gives the bound three \cite{DDMS}. The equality
$[P_2:P_3]=2$ then gives the bound four.
\end{proof}

In either family a proper enlargement $\Sigma\subsetneq\Theta$
is detected by a quotient of order two. The parity of the norm
valuation at any new prime vanishes on the smaller group and
is nonzero on the larger group. Thus none of these natural
inclusions gives a pro-$2$ Grothendieck pair.
\subsection{Profinite commensurability}\label{sec:hurwitz-full-profinite}
\label{def:rigidity-comparisons}
Two groups are \emph{abstractly commensurable} if they have
isomorphic finite-index subgroups and \emph{profinitely
commensurable} if their completions have isomorphic open subgroups.
A finitely generated residually finite group is \emph{profinitely
rigid relative to a class} if its completion determines its
isomorphism type in that class. Absolute rigidity takes all finitely
generated residually finite groups as competitors.

Write $\mathcal A_{\mathrm{nf}}$ for the groups abstractly commensurable with
an $S$-arithmetic subgroup of a simply connected, absolutely almost
simple group $\mathbf G$ over a number field $k$, where $S$ contains
the archimedean places and
\begin{equation}\label{eq:reduced-higher-rank}
 \sum_{v\in S}\operatorname{rank}_{k_v}\mathbf G\geq2,
 \qquad \operatorname{rank}_{k_v}\mathbf G\geq1
 \quad(v\in S\text{ finite}).
\end{equation}
These are \emph{reduced} ambient triples. Compact finite local factors
have been removed from $S$, which changes the integral groups only
up to commensurability \cite[Lemma~7]{Aka2012}.

By Aka and Kammeyer, for groups in $\mathcal A_{\mathrm{nf}}$, profinite commensurability
preserves the $\mathbb Q_r$-Lie algebras
\begin{equation}\label{eq:analytic-invariant}
 \mathfrak a_r(\Gamma)=
 \bigoplus_{\substack{v\mid r\\v\notin S}}
 \operatorname{Lie}_{\mathbb Q_r}\mathbf G(k_v)
 \qquad(r\text{ a rational prime}).
\end{equation}
It also preserves $[k:\mathbb Q]$ and $\dim\mathbf G$
\cite[Propositions~14 and~18, Lemma~15]{Aka2012}
\cite[Proposition~18 and Corollary~19]{Kammeyer2021}.
These invariants do not require the congruence subgroup property.
Their applicability to the stated virtual class follows by intersecting
the isomorphic open subgroups with the completions of finite-index
arithmetic subgroups. Finite index does not change the local Lie
algebras.

\begin{theorem}[Quaternionic specialization of the arithmetic invariant]
\label{thm:rational-quaternion-commensurability}
Let $D/\mathbb Q$ be a quaternion algebra, $\mathcal O$ an order,
and $\Sigma$ a finite set of rational primes at which $D$ is split.
Put $S=\{\infty\}\cup\Sigma$ and
\[
 H_{D,\Sigma}=
 \{x\in\mathcal O\otimes\mathbb Z[1/\Sigma]:
                         \operatorname{Nrd}(x)=1\}.
\]
Assume $\operatorname{rank}_{S}\operatorname{SL}_1(D)\geq2$.
If $\Gamma$ is abstractly commensurable with $H_{D,\Sigma}$ and
$\Lambda\in\mathcal A_{\mathrm{nf}}$ is profinitely commensurable
with $\Gamma$, then the reduced ambient triple of $\Lambda$ is
\[
 (\mathbb Q,\operatorname{SL}_1(D),\{\infty\}\cup\Sigma).
\]
In particular, $\Lambda$ and $\Gamma$ are abstractly commensurable.
\end{theorem}
\begin{proof}
Let $(k,\mathbf H,T)$ be the reduced triple of $\Lambda$.
The cited degree and dimension invariants give $k=\mathbb Q$ and
$\dim\mathbf H=3$.  Thus $\mathbf H=\operatorname{SL}_1(D')$
for a quaternion algebra $D'/\mathbb Q$.  Since
\[
 \mathfrak a_r(\Gamma)=
 \begin{cases}
 0,&r\in\Sigma,\\
 \mathfrak{sl}_1(D\otimes\mathbb Q_r),&r\notin\Sigma,
 \end{cases}
\]
the vanishing places recover $T=\{\infty\}\cup\Sigma$.
For $r\notin\Sigma$, the Lie-algebra isomorphism recovers the local
quaternion algebra.  Indeed, on the trace-zero subspace, multiplication
is $xy=\frac12[x,y]+\frac18B(x,y)1$, where $B$ is the Killing form.
For $r\in\Sigma$, both quaternion algebras are split, for $D'$ by
the reduced condition \eqref{eq:reduced-higher-rank}.
They therefore have the same finite ramification set.  Reciprocity
determines ramification at the unique real place, and the
classification by ramification sets gives $D\cong D'$
\cite[Main Theorem~14.1.3]{Voight2021}.
Equal ambient triples give abstractly commensurable arithmetic groups
\cite[Corollary~16]{Kammeyer2021}.
\end{proof}

For the Hamilton algebra, $2$ and $\infty$ are ramified.
The compact factor at $2$ remains in \eqref{eq:analytic-invariant},
so the reduced set of places for the norm-one group is
$\{\infty\}\cup\Sigma$.

\begin{lemma}\label{lem:projective-to-norm-one}
Both $\Gamma_\Sigma$ and $\Gamma'_\Sigma$ are abstractly
commensurable with $H_{D,\Sigma}$.
\end{lemma}
\begin{proof}
The groups of \cite[Section~3.6]{RSV} have finite index in the
projective Hurwitz $S$-unit group $L_\Sigma$, with
$S=\{2,\infty\}\cup\Sigma$.  Equivalently, their transitive
vertex action and the finite vertex stabilizer of $L_\Sigma$ give
finite index.  The reduced norm defines a homomorphism
\[
 \delta:L_\Sigma\longrightarrow
                  \mathbb Q^\times/(\mathbb Q^\times)^2
\]
with finite image, since its squareclasses are supported on
$\{2\}\cup\Sigma$.  If a representative has square norm, divide
it by a rational square root to obtain a norm-one representative
integral outside $\{2\}\cup\Sigma$.  It is integral at $2$ as
well, since norm-one elements of a local division algebra are units
of its maximal order.  Consequently $\ker\delta$ is the projective
image of $H_{D,\Sigma}$, with kernel $\{\pm1\}$.
For an odd prime $r\notin\Sigma$, the reduction kernel $H(r)$ in
$H_{D,\Sigma}$ has finite index and excludes $-1$.  Its projective
image therefore lifts isomorphically.  Intersecting that image with
either canonical group gives isomorphic finite-index subgroups, as
required.
\end{proof}

\begin{corollary}[Recovery of the tree primes]\label{cor:canonical-hurwitz-rigidity}
Let $|\Sigma|,|\Theta|\ge2$. Within either fixed canonical Hurwitz
family, the corresponding groups $G_\Sigma,G_\Theta$ satisfy
\[
 \begin{aligned}
  \widehat{G_\Sigma}\cong\widehat{G_\Theta}
   &\iff G_\Sigma,G_\Theta\text{ are profinitely commensurable}\\
   &\iff \Sigma=\Theta \iff G_\Sigma\cong G_\Theta\\
   &\iff G_\Sigma,G_\Theta\text{ are abstractly commensurable}.
 \end{aligned}
\]
In particular no full profinite Grothendieck pair can join
members with distinct prime sets.
\end{corollary}
\begin{proof}
By Lemma~\ref{lem:projective-to-norm-one} the invariant
$\mathfrak a_r(G_\Sigma)$ vanishes exactly on $\Sigma$. Elsewhere
it is $\mathfrak{sl}_2(\Q_r)$ for $r$ odd and
$\mathfrak{sl}_1(D\otimes\Q_2)$ for $r=2$. Thus profinite
commensurability recovers $\Sigma$, which determines the group
in each fixed construction. Abstract commensurability implies
profinite commensurability, since finite-index subgroups carry
the induced profinite topology.
\end{proof}

\section{Quaternionic lattices in odd characteristic}\label{sec:odd-local-four}

For an odd prime power $q=p^f$, put $K=\mathbb F_q(t)$,
$E=\mathbb F_{q^2}$, and let $\sigma$ act on $E(t)$ by
$\sigma(a)=a^q$ on constants and $\sigma(t)=t$. Consider
\[
 D=E(t)\oplus E(t)\pi,
 \qquad \pi^2=t,\qquad \pi a=\sigma(a)\pi\quad(a\in E(t)).
\]
This quaternion algebra over $K$ is ramified at $0$ and $\infty$.
For a nonempty set $S_0\subseteq\mathbb F_q^\times$, write
$S=\{0,\infty\}\cup S_0$ and define the projective group
\begin{equation}\label{eq:intro-global-lattice}
 \Gamma_S=
 \left\langle [1+a\pi]:
   a\in E^\times,\quad
   N_{E/\mathbb F_q}(a)=\tau^{-1}
   \text{ for some }\tau\in S_0\right\rangle
 \leq D^\times/K^\times.
\end{equation}
Each $\tau$ is a colour, corresponding to the split rational place
$t=\tau$. We also write $\Gamma_{S_0}$ when only the colours are indicated.
The construction gives a torsion-free lattice acting
simply transitively on vertices of $T_{q+1}^{d}$, where
$d=|S_0|$ and $T_{q+1}$ is the regular tree of valency $q+1$
\cite{RSV}. Here higher rank means $d\ge2$.

At $0$ write $D_0=E((\pi;\sigma))$, $\mathcal O_0=E[[\pi;\sigma]]$,
$\mathfrak m=\pi\mathcal O_0$, $k=\F_p$ and
\[
 U_m=\SL_1(D_0)\cap(1+\mathfrak m^m),\qquad U=U(q)=U_1.
\]
For an epimorphism of pro-$p$ groups with nontrivial kernel $J$,
its depth is the largest $d$ such that $J\subseteq C_d(P)$, where
$P$ denotes the source. Such $d$ exists since every finite $p$-group
is nilpotent.

\begin{theorem}[Local depth bound and finite criterion]
\label{thm:odd-depth-four}
Every epimorphism of pro-\(p\) groups \(P\to U\) with nontrivial kernel has
depth at most four. In other words, its kernel cannot lie
in \(C_5(P)\). If \(\Gamma\) is a finitely generated group with
dense image in \(U\), the following conditions are equivalent.
\begin{enumerate}
\item the natural epimorphism \(\widehat\Gamma_p\to U\) is an
isomorphism.
\item the natural map
\(\Gamma/\lambda_4(\Gamma)\to U/U_5\) is an isomorphism.
\item \([\Gamma:\lambda_4(\Gamma)]=q^6\).
\end{enumerate}
Under these conditions, writing \(\iota:\Gamma\to U\) for the
given map, we have for every \(n\geq0\)
\[
 \lambda_n(\Gamma)=\iota^{-1}(U_{n+1}),\qquad
 \lambda_n(\Gamma)/\lambda_{n+1}(\Gamma)\cong
 \begin{cases}
  (\mathbb F_p)^{2f},& n\text{ even},\\
  (\mathbb F_p)^f,& n\text{ odd},
 \end{cases}
 \qquad
 [\Gamma:\lambda_n(\Gamma)]=q^{\lceil3n/2\rceil}.
\]
For \(q=3\), the local depth bound improves to one.
\end{theorem}

\subsection{Local layers and density of the arithmetic generators}

The projective principal-unit group is naturally isomorphic to
\(U\). Indeed, squaring is an automorphism of
\(1+t\mathbb F_q[[t]]\), and
\[
 g\longmapsto g/\sqrt{\operatorname{Nrd}(g)}
 \quad(g\in1+\mathfrak m)
\]
has precisely the central principal units as kernel. This
identification preserves the congruence filtration. Taking a
leading coefficient in the norm-one model gives
\begin{equation}
\label{eq:odd-local-layers}
 U_m/U_{m+1}\cong
 \begin{cases}
 E,&m\text{ odd},\\
 E_0=\ker\operatorname{Tr}_{E/\mathbb F_q},&m\text{ even}.
 \end{cases}
\end{equation}
The isomorphisms here are additive. Every listed coefficient is
realized by normalizing \(1+a\pi^m\) to norm one, taking arbitrary
\(a\in E\) in odd degree and \(a\in E_0\) in even degree. Its
reduced norm differs from one first in degree at least \(2m\),
so normalization preserves the indicated leading coefficient.

The associated graded commutator is
\begin{equation}
\label{eq:odd-leading-bracket}
 [a\pi^m,b\pi^n]
   =\bigl(a\sigma^m(b)-b\sigma^n(a)\bigr)\pi^{m+n}.
\end{equation}
Bracketing degree \(m\) with degree one spans the next layer.
For odd \(m\), the coefficients \(a\bar b-b\bar a\) span
\(E_0\). For even \(m\) and fixed \(0\ne a\in E_0\),
\(ab-b\bar a=2ab\) ranges over \(E\).
Consequently
\[
 [U_m,U]=U_{m+1},\qquad C_m(U)=U_m.
\]
Indeed, the closed group \([U_m,U]\) contains \([U_{j-1},U]\) for every \(j\geq m+1\),
and the latter surjects onto \(U_j/U_{j+1}\).
Successively cancelling coefficients and taking a limit proves
that \([U_m,U]\) contains all of \(U_{m+1}\).
Also, characteristic \(p\) gives
\((1+z)^p=1+z^p\), whence
\[
 U_m^p\subseteq U_{pm}\subseteq U_{m+1}.
\]
It follows that
\begin{equation}
\label{eq:odd-local-series}
 \lambda_n(U)=U_{n+1},\qquad
 U_{\mathrm{ab}}=U/U_2\cong(\mathbb F_p)^{2f}.
\end{equation}

\begin{lemma}\label{lem:norm-span}
For $h\ge2$ the norm-one subgroup of $\F_{q^h}^\times$ over
$\F_q$ spans $\F_{q^h}$ over $\F_p$.
\end{lemma}
\begin{proof}
Its span is a finite unital subalgebra, hence a field. Every
proper subfield has at most $q^{h/2}$ elements, whereas the group
has $1+q+\cdots+q^{h-1}>q^{h/2}$ elements.
\end{proof}

\begin{corollary}\label{lem:ijac-one-color-generates}
Each colour alone generates a dense subgroup of $U$.
Every $\Gamma_S$ embeds in $U$ and is residually $p$.
\end{corollary}
\begin{proof}
The coefficients for one colour form a coset of $\mu_{q+1}$ in
$E^\times$. By Lemma~\ref{lem:norm-span} their images span
$U/U_2=U/\Phi(U)$, so the Frattini criterion gives density.
The scalar kernel of normalization gives injectivity on projective
classes, since a global element scalar in $D_0$ is central in $D$.
\end{proof}

\subsection{Graded Lie algebra cohomology}

Let
\[
 L=\bigoplus_{m\geq1}U_m/U_{m+1}
\]
be the ordinary graded Lie algebra over \(k\). A weight-\(N\)
cochain is supported on arguments whose degrees sum to \(N\).
Each weight complex is finite dimensional.
The torus \(T=\mu_{q+1}\) acts by conjugation.
Fix an algebraic closure \(\Omega\) of \(k\), an embedding
\(E\hookrightarrow\Omega\), and characters
\[
 \chi_i(t)=t^{2p^i},\qquad 0\leq i<f.
\]
Write \(\Omega(\chi)\) for a one-dimensional module of character
\(\chi\).

\begin{lemma}[All weights and torus characters]
\label{lem:odd-all-lie-cohomology}
There are isomorphisms of \(T\)-modules
\begin{equation}
\label{eq:odd-lie-cohomology-table}
 H^2(L,k)_N\otimes_k\Omega\cong
 \begin{cases}
 \displaystyle
 \bigoplus_{0\leq i<j<f}\;
 \bigoplus_{\varepsilon,\eta\in\{1,-1\}}
       \Omega(\chi_i^\varepsilon\chi_j^\eta),
       &N=2,\\[3pt]
 \displaystyle
 \bigoplus_{i=0}^{f-1}
       \bigl(\Omega(\chi_i^2)\oplus\Omega(\chi_i^{-2})\bigr),
       &N=4,\\[3pt]
 \Omega^f\text{ with trivial }T\text{-action},
       &2p\mid N,\ N>0,\\
 0,&\text{otherwise}.
 \end{cases}
\end{equation}
In particular, every component of weight at least five is
\(T\)-trivial, possibly zero. For \(q=3\), every component of
weight at least two is \(T\)-trivial.
\end{lemma}

\begin{proof}
Restriction of scalars followed by extension to \(\Omega\)
splits \(L\otimes_k\Omega\) into \(f\) Lie algebra summands.
Indeed the coefficient algebra over \(\F_q\) splits under the
\(f\) embeddings of \(\F_q\), and in each factor
\(E\otimes_{\F_q}\Omega=\Omega\oplus\Omega\) with \(\sigma\)
interchanging the coordinates. Using \((1,0),(0,1)\) in odd degrees
and \((1,-1)\) in even degrees gives the homogeneous basis
\[
 X_a,Y_a\quad(\deg=2a+1,\ a\geq0),\qquad
 H_b\quad(\deg=2b,\ b\geq1),
\]
with brackets
\begin{equation}
\label{eq:odd-split-brackets}
 [X_a,Y_c]=H_{a+c+1},\qquad
 [H_b,X_a]=2X_{a+b},\qquad
 [H_b,Y_a]=-2Y_{a+b}.
\end{equation}
All same-root and Cartan brackets vanish. In summand \(i\),
\(T\) has characters \(\chi_i,\chi_i^{-1},1\) on
\(X_a,Y_a,H_b\), respectively.

We first calculate one summand. At odd weight \(2m+1\geq3\),
an alternating cocycle \(c\) is determined by
\[
 A_a=c(X_a,H_{m-a}),\qquad
 B_a=c(Y_a,H_{m-a}),\qquad 0\leq a<m.
\]
The cocycle identities on
\((X_0,X_a,Y_{m-1-a})\) and
\((Y_0,Y_a,X_{m-1-a})\) give
\(A_a=A_0\) and \(B_a=B_0\).
For \(m=1\) constancy is automatic.
The functional supported in degree \(2m+1\) with
\(\ell(X_m)=-A_0/2\) and \(\ell(Y_m)=B_0/2\)
satisfies \(c(v,w)=\ell([v,w])\).
Thus every odd-weight cocycle is a coboundary. Weight one
has no two-cochains.

At even weight \(2m\), use the formal root grading to separate
the \(XX\), \(YY\), and mixed-root components. This grading
remains valid even if some finite-torus characters coincide.
For the \(XX\) component put
\[
 f_a=c(X_a,X_{m-1-a}),\qquad
 f_{m-1-a}=-f_a.
\]
The identity on \((H_j,X_a,X_b)\), where
\(j+a+b=m-1\), gives \(f_{a+j}+f_a=0\).
There is one free value when \(m=2\).
For \(m\geq3\), taking
\((j,a,b)=(m-2,0,1)\) and \((1,0,m-2)\), and using
alternation, gives \(f_1=f_0\) and \(f_1=-f_0\).
Since \(p\ne2\), these vanish, and the same recurrence kills
all remaining values. For \(m=1\) there is no \(XX\)
component. The \(YY\) calculation is identical. These two
classes at weight four are not coboundaries, because
same-root brackets vanish. Their character pair is
\(\chi_i^2,\chi_i^{-2}\).

For the mixed-root component write
\[
 A_a=c(X_a,Y_{m-1-a})\quad(0\leq a<m),\qquad
 B_j=c(H_j,H_{m-j})\quad(1\leq j<m).
\]
The identity on \((H_j,X_a,Y_b)\), with
\(j+a+b=m-1\), is
\[
 B_j=2(A_{a+j}-A_a).
\]
For \(m\geq2\) this gives
\[
 A_a=A_0+ad,\qquad B_j=2jd.
\]
The condition \(B_{m-j}=-B_j\) is exactly \(md=0\).
The constant \(A_0\) is a coboundary, obtained by evaluation
on \(H_m\). The displayed recurrences also suffice for the
cocycle identities. The only other relevant triple types
are the same-root types already treated and three Cartan
elements, whose brackets vanish. Consequently there is one
mixed-root class exactly when \(p\mid m\). It is \(T\)-trivial.
At \(m=1\), the sole value \(A_0\) is a coboundary.

Finally,
\[
 H_2(A\oplus B,k)\cong H_2(A,k)\oplus H_2(B,k)
                 \oplus\bigl(H_1(A,k)\otimes_k H_1(B,k)\bigr).
\]
Each summand above has its first homology entirely in degree
one, with the two root characters. Therefore the additional
cross-summand classes occur only in weight two and have
precisely the four characters for each \(i<j\) in
\eqref{eq:odd-lie-cohomology-table}. Dualizing reverses
characters, but each displayed character list is closed
under inversion. This proves the table.

For \(N\geq5\), its only nonzero entries are trivial.
If \(q=3\), there is one summand, no weight-two cross term,
and \(t^{4}=1\) on \(T=C_4\). The weight-four characters are
also trivial. The asserted conclusions follow.
\end{proof}

\subsection{A depth bound from central extensions}
For continuous cohomology with trivial coefficients $k$, the
vanishing theorem of Prasad and Raghunathan \cite{PR} in the
form stated in \cite[p.~2 of the author manuscript]{Ershov} gives
\begin{equation}\label{eq:odd-PR-vanishing}
 H^2_{\cts}(\SL_1(D_0),k)=0 .
\end{equation}
Reduction modulo $\mathfrak m$ gives $\SL_1(D_0)=U\rtimes T$.
Since $p\nmid |T|$, Hochschild--Serre yields
\begin{equation}\label{eq:odd-no-invariants}
 H^2_{\cts}(U,k)^T=0 .
\end{equation}

\begin{lemma}\label{lem:odd-elementary-depth}
A pro-$p$ epimorphism $f:V\to U$ with kernel $C_p$ has depth
at most four, and at most one if $q=3$.
\end{lemma}
\begin{proof}
The kernel is central since $|\Aut(C_p)|=p-1$. Suppose its
depth is $d\ge2$. To retain the torus action take the fibre
product of all translates of the extension,
\[
 \mathcal E=\{(u,(v_t)_{t\in T})\in U\times V^T:
                        f(v_t)=t\cdot u\text{ for all }t\in T\}.
\]
Here $V^T$ denotes a direct product. The kernel of $\mathcal E\to U$
is central and is the permutation module $W=\prod_{t\in T}k$, with $s\in T$
acting on $\mathcal E$ by
$(u,(v_t))\mapsto(s\cdot u,(v_{ts}))$. Write
$W_j=W\cap C_j(\mathcal E)$. Projection at the identity of $T$
maps $\mathcal E$ onto $V$, hence maps $W_d$ onto $\ker f$.
Indeed every element of $\ker f$ lifts in $C_d(\mathcal E)$
and such a lift lies over $1\in U$.

The sum of the coordinates $\epsilon:W\to k$ is $T$-invariant.
The induced extension $\mathcal E/\ker\epsilon$ has $T$-fixed
class in $H^2_{\cts}(U,k)$, so it splits by
\eqref{eq:odd-no-invariants}. Its central kernel meets its derived
group trivially. Consequently $W_2\subseteq\ker\epsilon$.
The fixed vectors of $W$ are the constant tuples, on which
$\epsilon$ is injective since $p\nmid |T|$. Thus $W_2^T=0$.

Choose $N\ge d$ maximal with $W_N\ne0$, possible since $W$ is
finite and $\bigcap_j C_j(\mathcal E)=1$. By Maschke's theorem
choose a $T$-stable complement $A$ of $W_N$ in $W$ and put
$V'=\mathcal E/A$. For every $j$ one has
\[
 (W/A)\cap C_j(V')=(W_j+A)/A .
\]
Thus the kernel $W/A\simeq W_N$ lies in $C_N(V')$ and meets
$C_{N+1}(V')$ trivially. In particular $V'_{\ab}=U_{\ab}$ is
elementary abelian. Each lower central factor is a quotient of a
tensor power of the first, so $\gr V'$ is a $k$-Lie algebra
generated in degree one. The graded central extension
\[
 0\longrightarrow W_N[N]\longrightarrow\gr V'
          \longrightarrow L\longrightarrow0
\]
places the kernel in degree $N$. Its class belongs to
$(H^2(L,k)_N\otimes_k W_N)^T$ by equivariance.
If $N\ge5$, or if $q=3$ and $N\ge2$, the first factor has
trivial action by Lemma~\ref{lem:odd-all-lie-cohomology} and
$W_N^T=0$. The class vanishes. A graded splitting would leave
a nonzero central summand in degree $N\ge2$ outside the algebra
generated by degree one. This contradiction proves the lemma.
\end{proof}

\begin{proof}[Proof of Theorem~\ref{thm:odd-depth-four}]
Let $J\ne1$ be the kernel of $P\to U$ and let $d$ be its depth.
Choose a continuous quotient of $J/(J\cap C_{d+1}(P))$ of order
$p$, and denote its kernel in $J$ by $J'$. Since
$[P,J]\subseteq J\cap C_{d+1}(P)\subseteq J'$, the subgroup $J'$
is normal in $P$. The map $P/J'\to U$ has depth at least $d$.
Apply Lemma~\ref{lem:odd-elementary-depth}.

Now let $P=\widehat\Gamma_p$ for a dense map $\Gamma\to U$.
By \eqref{eq:odd-closure-lambda} and \eqref{eq:odd-local-series}
the natural map $P/\lambda_4(P)\to U/U_5$ is onto, and the target
has order $q^6$. If the orders agree, abelianization gives, with
$B=P_{\ab}$,
\[
 B/p^4B\cong (U/U_5)_{\ab}\cong k^{2f}.
\]
As $B$ is finitely generated over $\Z_p$, this forces $B\simeq k^{2f}$.
Multilinearity of iterated commutators now gives
$C_j(P)^p\le C_{j+1}(P)$ and hence $\lambda_j(P)=C_{j+1}(P)$.
The kernel lies in $\lambda_4(P)=C_5(P)$ and must be trivial.
The converse and all filtration formulas follow from
Proposition~\ref{prop:completion-comparison} and
\eqref{eq:odd-local-layers}--\eqref{eq:odd-local-series}.
\end{proof}

\subsection{The two-tree group over \texorpdfstring{$\F_3$}{F3}}

There is only one colour set of size at least two when $q=3$.
Its square presentation is
\[
 \Gamma=\langle a,b,c,d\mid
 acb^{-1}c,\ adbd,\ ac^{-1}ad^{-1},\ cbd^{-1}b\rangle.
\]

Eliminating $b=cac$ and $d=ac^{-1}a$ and setting $x=a,y=c$
gives $\Gamma=\langle x,y\mid r_x,r_y\rangle$, where
\begin{equation}\label{eq:p3-relators}
 r_x=x^2y^{-1}xyxyxy^{-1}x,\qquad
 r_y=y^2xyx^{-1}yx^{-1}yxy .
\end{equation}
The exponent-sum vectors $(6,0),(0,6)$ give $\Gamma_{\ab}=C_6^2$.
Thus the natural map $\widehat\Gamma_3\to U(3)$ induces an
isomorphism on abelianizations. Its kernel lies in
$C_2(\widehat\Gamma_3)$ and is trivial by the depth-one bound.

\begin{proposition}\label{prop:p3-parity}
Let $J$ be the kernel of the parity map on $x,y$ to $C_2^2$.
The inclusions $J<\Gamma$ and $M<\Gamma$ for all three
intermediate subgroups $J<M<\Gamma$ are pro-$3$ Grothendieck pairs.
\end{proposition}
\begin{proof}
For a nontrivial character of $C_2^2$ with signs $(s,t)$,
write $X=f(x)$, $Y=f(y)$. Applying \eqref{eq:cover-cocycle}
to \eqref{eq:p3-relators} gives the following left sides in $\F_3$.
\[
 \begin{array}{c|rr}
 (s,t)&r_x&r_y\\\hline
 (1,-1)&2X&0\\
 (-1,1)&0&2Y\\
 (-1,-1)&4(Y-X)&4(X-Y)
 \end{array}
\]
The solutions in each row are precisely the multiples of
$(s-1,t-1)$. Thus $C_2^2$ acts trivially on $H_1(J,\F_3)$.
Lemma~\ref{lem:cyclic-cover} applies both to $J<\Gamma$ and to
$J<M$, hence also gives the isomorphism for $M<\Gamma$.
\end{proof}
Appendix~\ref{app:p3} determines the full pronilpotent completion
and every ordinary lower central factor of $\Gamma$.

\section{The prime-field calculation}\label{sec:ijac-class4-certificates}
We call a lattice \emph{certified} when its natural map
$\widehat{\Gamma_S}_p\to U(q)$ is an isomorphism.
The first step reduces the computation to pairs of colours.

\begin{proposition}\label{prop:ijac-propagation}
Let $A\subseteq\F_q^\times$ have at least two elements.
Join two colours if their two-colour lattice is certified.
If this graph on $A$ is connected, then $\Gamma_A$ is certified.
\end{proposition}
\begin{proof}
In $P=\widehat{\Gamma_A}_p$ let $H_a$ be the closed subgroup
generated by colour $a$. For an edge $\{a,b\}$ the image of
$\widehat{\Gamma_{\{a,b\}}}_p\simeq U(q)$ in $P$ equals both
$H_a$ and $H_b$, by Corollary~\ref{lem:ijac-one-color-generates}.
Connectedness makes all these subgroups equal to $P$. For any
edge the resulting surjection $U(q)\to P$ is a section of the
natural map $P\to U(q)$, proving the assertion.
\end{proof}

\subsection{The square presentation}
Let $q=p\ge5$ be prime, let $\delta$ generate $\F_{p^2}^\times$,
and put $N=p^2-1$. In \cite[Corollary~2.35]{RSV} a generator
$a_i=[1+\delta^i\pi]$, $i\in\Z/N\Z$, has colour $c=i\bmod(p-1)$
corresponding to the place $\tau_c=\delta^{-c(p+1)}$.
We use $\Gamma_A$ also for the group specified by a set $A$ of
colour indices. The relations are $a_{i+N/2}=a_i^{-1}$ and,
for distinct colours,
\begin{equation}\label{eq:ijac-square-word}
 \begin{gathered}
 a_i a_j a_l^{-1}a_k^{-1}=1,\qquad
 \delta^x=1+\delta^{j-i},\qquad y=x+i-j,\\
 l=i-(p-1)x,\qquad k=j-(p-1)y\pmod N.
 \end{gathered}
\end{equation}
For two colours, pairing inverses leaves $m=p+1$ generators and
$(p+1)^2/4$ square relators up to cyclic permutation and inversion.
Translating all indices preserves the presentation because $x,y$
depend only on $j-i$. It therefore suffices to treat
\begin{equation}\label{eq:ijac-normalized-pairs}
 A=\{0,t\},\qquad 1\le t\le p-2 .
\end{equation}

\subsection{The universal class-four quotient}
Since $4<p$, Lazard's correspondence identifies the universal
class-four pro-$p$ quotient with a nilpotent $\Z_p$-Lie algebra
obtained by imposing the relator logarithms
\cite{Lazard,Garaialde}. We retain the full $\Z_p$-module structure.

The free class-four $\mathbb Z_p$-Lie algebra on two generators has the
following basis.
\[
 X,\ Y,\ Z=[X,Y],\ A=[X,Z],\ B=[Y,Z],\
 C=[X,A],\ D=[Y,A]=[X,B],\ E=[Y,B].
\]
Their degrees are $1,1,2,3,3,4,4,4$.  The equality defining $D$ is a
Jacobi identity.  The exact Baker--Campbell--Hausdorff polynomial through
class four is
\begin{align}\label{eq:ijac-bch}
 \operatorname{BCH}(u,v)
 ={}&u+v+\tfrac12[u,v]
 +\tfrac1{12}\bigl([u,[u,v]]+[v,[v,u]]\bigr)\notag\\
 &-\tfrac1{24}[v,[u,[u,v]]].
\end{align}
All displayed denominators are units in $\mathbb Z_p$.  Relator
logarithms are evaluated by repeated use of \eqref{eq:ijac-bch}, with
an inverse letter represented by the negative of its logarithm.

In the free class-four Lie algebra on the $m$ generators, choose
$m-2$ relator logarithms with invertible linear block $D_0$
modulo $p$ on the last $m-2$ generators. The computation checks
that these choices exist. Fix the first two generators $X,Y$
and send each remaining generator to its selected logarithm.
The linear part is invertible, so this endomorphism is invertible
successively in degrees $1,\ldots,4$. Killing the chosen relators
therefore leaves the free Lie algebra of class four on $X,Y$.

If $C_0$ is the linear block on $X,Y$, the initial substitutions
are $-D_0^{-1}C_0$. In each higher degree correct them by applying
$-D_0^{-1}$ to the residuals of the selected equations. Brackets
involving a correction contribute only in higher degrees.
After substitution the full relation ideal is spanned over $\Z_p$
by each remaining relator logarithm $r$ and
\[
 [r,V_1],\quad [[r,V_1],V_2],\quad [[[r,V_1],V_2],V_3],
 \qquad V_j\in\{X,Y\}.
\]
Indeed this span is stable under bracketing with $X,Y$ by the
class bound, hence with all Lie words by Jacobi.

For the $137$ normalized pairs \eqref{eq:ijac-normalized-pairs} with
\begin{equation}\label{eq:ijac-prime-range}
 p\in\mathcal P=\{5,7,11,13,17,19,23,29,31\}
\end{equation}
the Smith valuations for the linear relations and for the full ideal
are respectively
\begin{equation}\label{eq:ijac-smith-target}
 (1,1)\qquad\text{and}\qquad (0,0,1,1,1,1,1,1).
\end{equation}
The calculation uses rational arithmetic with $p$-unit denominators
and Smith reduction modulo $p^{10}$. All pivots have valuation zero
or one, so these valuations are exact. For $p=5,7,11,13$ an
independent calculation in the truncated free associative algebra,
followed by integer Smith reduction, agrees in all $28$ cases
(Appendix~\ref{app:certificates}).

\begin{theorem}[Prime fields]\label{thm:ijac-certified-primes}
Let $p\in\mathcal P\cup\{3\}$. Every standard lattice over $\F_p$
with at least two colours satisfies
\begin{equation}\label{eq:ijac-certified-pair}
 \widehat{\Gamma_S}_p\xrightarrow{\sim}U(p),\qquad
 \lambda_j(\Gamma_S)=\Gamma_S\cap U_{j+1}.
\end{equation}
Its lower exponent-$p$ ranks alternate between two and one, giving
width two and average width $3/2$.
\end{theorem}
\begin{proof}
For a normalized pair and $p\ge5$, put $P=\widehat{\Gamma_A}_p$.
By \eqref{eq:ijac-smith-target}, $|P/C_5(P)|=p^6=|U/U_5|$.
The map between these quotients is surjective by
Corollary~\ref{lem:ijac-one-color-generates}. Its kernel is trivial,
so $\ker(P\to U)\subseteq C_5(P)$. Theorem~\ref{thm:odd-depth-four}
and Proposition~\ref{prop:ijac-propagation} give the result.
The case $p=3$ was proved in Section~\ref{sec:odd-local-four}.
\end{proof}

\begin{corollary}\label{cor:ijac-p-primary-ordinary}
For any certified $\Gamma=\Gamma_S$ over $\F_q$, every ordinary
lower central factor is finite and its $p$-primary part satisfies
\[
 (C_n(\Gamma)/C_{n+1}(\Gamma))_{(p)}\cong U_n/U_{n+1}
 \cong\begin{cases}
 C_p^{2f},&n\text{ odd},\\
 C_p^f,&n\text{ even}.
 \end{cases}
\]
\end{corollary}
\begin{proof}
Since $\Gamma_{\ab}$ is finitely generated and its pro-$p$
completion $U/U_2$ is finite, $\Gamma_{\ab}$ is finite.
Its tensor powers surject onto the successive lower central
factors. Thus $\Gamma/C_{n+1}(\Gamma)$ is finite nilpotent, and
its maximal $p$-quotient is $U/C_{n+1}(U)=U/U_{n+1}$ by
universality. Taking successive kernels proves the assertion.
\end{proof}

\section{Infinite-index pairs and full profinite rigidity}
\label{sec:local-versus-global-rigidity}
\subsection{Inclusions of quaternionic lattices}
\label{subsec:prop-grothendieck}

Let $X_S=\Gamma_S\backslash\prod_{s\in S_0}T_{q+1}$ and put
$d=|S_0|$. In odd characteristic this is a finite aspherical cube
complex with one vertex and no cell inversions, by \cite{RSV}.

\begin{lemma}[Euler characteristic and cohomological dimension]
\label{lem:tree-rank-and-euler}
For every odd-characteristic lattice $\Gamma_S$,
\[
 \chi(\Gamma_S)=\left(\frac{1-q}{2}\right)^d,
 \qquad \operatorname{cd}_{\mathbb Z}\Gamma_S=d.
\]
\end{lemma}

\begin{proof}
For each choice of $j$ colours, the vertex has $(q+1)^j$
incident cube corners. Dividing by $2^j$ and taking the alternating
sum gives $\chi=(1-(q+1)/2)^d$. The contractible product of trees
gives $\cd_{\Z}\Gamma_S\le d$. Its compactly supported top
cohomology is $H^d(\Gamma_S;\Z\Gamma_S)$ by the cellular resolution,
and is nonzero. Indeed, the cochain supported on a single oriented
$d$-cube pairs to one with the locally finite cycle given by a
product of bi-infinite geodesics through its edges.
\end{proof}

\begin{theorem}[Arithmetic Grothendieck pairs]
\label{thm:prop-grothendieck-pairs}
Let $q=p^f>3$ be odd, and let $S_0\subsetneq T_0\subseteq\F_q^\times$
with $|S_0|\ge2$. If both lattices are certified, then
$\Gamma_S<\Gamma_T$ is an infinite-index pro-$p$ Grothendieck
pair of torsion-free finitely presented groups with cohomological
dimensions $|S_0|$ and $|T_0|$. This holds for every such nesting
over the prime fields $5\le p\le31$.

For every proper nesting, even without the certification hypothesis,
there is an epimorphism
\[
 \Gamma_T\twoheadrightarrow C_2^{\,|T_0\setminus S_0|}
\]
killing $\Gamma_S$. Thus inclusion fails to be surjective on both
full profinite and pronilpotent completions.
\end{theorem}
\begin{proof}
The two local maps are restrictions of the same projective
embedding. Under the completion identifications the induced map
is the identity of $U(q)$. Residual $p$ follows from
Corollary~\ref{lem:ijac-one-color-generates}. The finite aspherical
cube complexes give finite presentations. A finite index would
equal $\chi(\Gamma_S)/\chi(\Gamma_T)$, whose absolute value is
less than one by Lemma~\ref{lem:tree-rank-and-euler}.
The prime-field assertion follows from Theorem~\ref{thm:ijac-certified-primes}.

For the final assertion use the reduced norm characters
\[
 [x]\longmapsto v_{t=\tau}(\Nrd x)\bmod 2,\qquad
                  \tau\in T_0\setminus S_0 .
\]
They are well defined because central scalars change the norm by
squares. A generator of colour $s$ has norm $1-t/s$, giving exactly
the indicated coordinate vector for each new colour.
\end{proof}

By Corollary~\ref{cor:grothendieck-finite-p-data}, these inclusions
identify every lower exponent-$p$ quotient. The norm characters show that the induced maps on full
completions are not surjective. For $q=5$ we can also distinguish
the abstract full completions by their abelianizations.

\subsection{Four full profinite classes over \texorpdfstring{$\F_5$}{F5}}
\begin{theorem}\label{thm:q5-relative-full-rigidity}
For $S_0,T_0\subseteq\F_5^\times$ of cardinality at least two,
\[
 \begin{aligned}
 \widehat{\Gamma_S}\cong\widehat{\Gamma_T}
 &\iff \Gamma_S\cong\Gamma_T
 \iff (\Gamma_S)_{\ab}\cong(\Gamma_T)_{\ab}\\
 &\iff T_0=cS_0\quad\text{for some }c\in\F_5^\times .
 \end{aligned}
\]
There are four classes, all with pro-$5$ completion $U(5)$.

\[
\begin{array}{c|c|c|c}
 \text{representative }S_0 & (\Gamma_S)_{\mathrm{ab}}
 &\chi(\Gamma_S)&\operatorname{cd}_{\mathbb Z}\Gamma_S\\\hline
 \{1,2\}&C_{10}\times C_{10}&4&2\\
 \{1,4\}&C_{10}\times C_{20}&4&2\\
 \{1,2,3\}&C_2\times C_{10}\times C_{10}&-8&3\\
 \{1,2,3,4\}&C_2^2\times C_{10}\times C_{10}&16&4
\end{array}
\]

\end{theorem}
\begin{proof}
Translation of generator indices in \eqref{eq:ijac-square-word}
realizes multiplication of the places by $c$. There are two orbits
of pairs, according as the two entries are opposite or not, one
orbit of triples and one of quadruples. For the abelianization take
$\F_{25}=\F_5[\delta]/(\delta^2+\delta+2)$. The element $\delta$
has order $24$ and the places $\delta^{-6i}$ are $1,3,4,2$
for $i=0,1,2,3$. After inverse pairing, take the Smith form of the
integer exponent-sum rows of \eqref{eq:ijac-square-word}.
For colour indices $\{0,1\},\{0,2\},\{0,1,2\},\{0,1,2,3\}$
the matrix sizes are $9\times6,9\times6,27\times9,54\times12$.
Their nonunit invariant factors are those displayed in the table
(Appendix~\ref{app:certificates}). They separate the four orbits.
Since the abelianizations are finite, they agree with the
topological abelianizations of the full completions.
\end{proof}

The first, third and fourth rows give the chain in the introduction.
The one-colour lattices form one further class, that of the free
group of rank three, distinguished by its infinite abelianization.

\subsection{Intrinsic invariants of the local group}
\begin{proposition}\label{prop:intrinsic-local-invariants}
The topological group $U(q)$ determines $p$ and $q$. If $G$ is finitely
generated and $\widehat G\cong\widehat{\Gamma_S}$ for a certified
lattice, then $\widehat G_p\cong U(q)$ and
$G/\lambda_n^{(p)}(G)\cong U(q)/U_{n+1}$ for every $n$.
\end{proposition}
\begin{proof}
The prime is read from the nontrivial finite quotients of $U(q)$
and $2f$ from $\dim_{\F_p}H^1_{\cts}(U(q),\F_p)$.
An isomorphism of full completions identifies the maximal
pro-$p$ quotients. Apply \eqref{eq:odd-closure-lambda}. In particular,
for fixed $p$ the closures of the ramified congruence subgroups
are the intrinsic kernels of the maps
$\widehat{\Gamma_S}\to\widehat{\Gamma_S}_p/
\lambda_n(\widehat{\Gamma_S}_p)$.
\end{proof}

\begin{theorem}[Infinite local cohomological dimension]
\label{thm:infinite-local-cd}
For every odd prime power $q=p^f$ and every positive integer $r$, the
group $U(q)$ contains a closed subgroup isomorphic to $\mathbb Z_p^r$.
Consequently
\[
 \operatorname{cd}_p(U(q))=\infty.
\]
\end{theorem}

\begin{proof}
The unramified quadratic subfield is $E((t))\subset D_0$, with
$E=\mathbb F_{q^2}$ and $\sigma(a)=a^q$. Choose $a\notin\mathbb F_q$.
For a positive integer $m$ prime to $p$, set
\[
 u_m=\frac{1+a t^m}{1+\sigma(a)t^m}.
\]
These commuting elements have norm one and lie in $U(q)$. Their first
nonzero coefficient is $(a-\sigma(a))t^m$.
For $z\in\mathbb Z_p\setminus\{0\}$, write $z=p^k z_0$ with
$z_0\in\mathbb Z_p^\times$. The power defined by continuity satisfies
\[
 u_m^z=1+\overline{z_0}(a-\sigma(a))^{p^k}t^{mp^k}
          +\text{higher powers of }t.
\]
Choose distinct $m_1,\ldots,m_r$ prime to $p$. In a nontrivial product
$\prod_i u_{m_i}^{z_i}$, the least exponent among
$m_i p^{v_p(z_i)}$ occurs only once, since their prime-to-$p$ parts
are distinct. Its coefficient cannot cancel. Therefore the continuous
homomorphism
\[
 \mathbb Z_p^r\longrightarrow U(q),\qquad
 (z_1,\ldots,z_r)\longmapsto\prod_i u_{m_i}^{z_i}
\]
is injective. Its image is closed by compactness.
Closed-subgroup monotonicity of $p$-cohomological dimension and
$\operatorname{cd}_p\mathbb Z_p^r=r$ now give the conclusion
\cite[Chapter I, Section 3]{SerreGC}.
\end{proof}

\section{Grothendieck pairs in triangle lattices}
\label{pv:section}

\subsection{The type-preserving subgroup}

Let $q=p^f$ with $p\ne3$, $E=\F_{q^3}$, $H=E^\times/\F_q^\times$
and $N=|H|=q^2+q+1$. Write $D\subset H$ for the projective points
of trace zero over $\F_q$. The CMSZ trace presentation
\cite{CMSZ} in the coordinates of \cite[Section~5]{Witzel} is
\begin{equation}\label{pv:eq:trace-presentation}
 \Gamma_q=\langle x_u\ (u\in H)\mid
 x_u x_{ud}x_{ud^{q+1}}=1\quad (u\in H,\ d\in D)\rangle .
\end{equation}
Here and below trace conditions on projective points may be checked
on any representatives. The type map sends each letter $x_u$ to
$1\in\Z/3\Z$. Denote its kernel by $L_q$.

\begin{theorem}\label{pv:thm:types}
The inclusion $L_q<\Gamma_q$ is a pro-$p$ Grothendieck pair of
index three. Both groups are torsion-free and finitely presented, with
\[
 \chi(L_q)=3\chi(\Gamma_q)=(q-1)^2(q+1).
\]
\end{theorem}

\begin{proof}
Cyclic permutation of a triangle replaces $(u,d)$ by $(ud,d^q)$
since $d^N=1$ in $H$. Each orbit has size three as $\Tr(1)\ne0$.
Keeping one face per orbit gives an equilateral triangle complex with
link the incidence graph of the projective plane, by the condition
$\Tr(v/u)=0$. Its girth is six, so the complex is locally CAT(0).
Its universal cover is contractible and any finite-order deck
transformation would have a fixed point. Counting cells gives
$\chi(\Gamma_q)=1-N+N(q+1)/3$. The cover for $L_q$ has three
times this Euler characteristic. Residual $p$ follows from the
faithful representation in Lemma~\ref{pv:lem:quotient-map} below.

By Lemma~\ref{lem:cyclic-cover} it suffices to prove triviality of
the deck action on $H^1(L_q,\overline{\F}_p)$. For a primitive
cube root $\omega$, \eqref{eq:cover-cocycle} gives the cocycle
equations for the edge values $h(u)$ in the $\omega$-eigenspace
\[
 h(u)+\omega h(ud)+\omega^2h(ud^{q+1})=0
 \qquad(u\in H,\ d\in D).
\]
Constant functions give coboundaries. As $p\nmid N$, the characters of $H$
form a basis of the functions on $H$. Each character $\rho$ occurring
in $h$ satisfies
\begin{equation}\label{pv:eq:character}
 1+\omega\rho(d)+\omega^2\rho(d)^{q+1}=0\qquad(d\in D).
\end{equation}
Every $a\ne1$ in $H$ has exactly one expression $d_1/d_2$ with
$d_i\in D$. Indeed, the independent equations $\Tr(z)=\Tr(az)=0$
determine one projective point $d_2$ by nondegeneracy of the trace
pairing. In particular $D$ generates $H$.

If $q\equiv-1\pmod3$, compare the $q$th power of
\eqref{pv:eq:character} with the same equation at $d^q\in D$.
The two coefficients are interchanged, so
$\rho(d)^q=\rho(d)^{q(q+1)}$. Hence $\rho(d)=1$, since the order
of $\rho(d)$ divides $N$ and is prime to $q$.

If $q\equiv1\pmod3$, identify $H$ with $\mu_N$ by $u\mapsto u^{q-1}$.
Now $D=\{z\in\mu_N:1+z+z^{q+1}=0\}$. Write $\rho(z)=z^n$.
Since $\omega^{q+1}=\omega^2$, \eqref{pv:eq:character} gives
$Y=\rho(D)\subseteq\omega^{-1}D$. Both $\omega,\omega^2$ belong to
$D$, while $1$ does not. Thus $3\mid n$, for otherwise
$\omega^{-1}\in Y$. Put $m=|\ker\rho|$ and $B=\rho(H)$. As
$N\equiv3\pmod9$, we have $3\mid m$, $9\nmid m$ and $3\nmid|B|$.

Each $b\ne1$ in $B$ has a unique expression $y/y'$ with $y,y'\in Y$,
by existence in $D$ and uniqueness in $\omega^{-1}D$. The $m$
preimages of $b$ each have a unique expression in $D$. Thus the
fibre sizes $s_y=|D\cap\rho^{-1}(y)|$ satisfy $s_y s_{y'}=m$
for all distinct $y,y'$. Three distinct points would have equal
fibre sizes, making $m$ a square. Exactly two would give
$|B|=|YY^{-1}|=3$. Hence $Y$ is a singleton and $B=1$.

In both cases $\rho$ is trivial. Thus both nontrivial eigenspaces
in cohomology vanish, as required.
\end{proof}

\subsection{A faithful representation and its finite quotients}

Put $A=E[[\tau;\sigma]]$ with $\tau u=\sigma(u)\tau=u^q\tau$.
In the pro-$p$ group
\[
 P_q=(1+\tau A)/(1+\tau^3\F_q[[\tau^3]])
\]
write $P_{q,n}$ for the image of $1+\tau^n A$. These subgroups
form a neighbourhood basis at the identity.

\begin{lemma}\label{pv:lem:quotient-map}
The assignment
\begin{equation}\label{pv:eq:quotient-map}
 x_u\longmapsto[1-u^{q-1}\tau]
\end{equation}
embeds $\Gamma_q$ in $P_q$.
\end{lemma}
\begin{proof}
Set $A_u=1-u^{q-1}\tau$, $B_u=1+u^{q-1}\tau+u^{q^2-1}\tau^2$.
Both depend only on the projective class of $u$, and
\[
 A_uB_u=A_u A_{ud}A_{ud^{q+1}}=1-\tau^3\qquad(d\in D).
\]
Indeed, with $a=u^{q-1}$, $b=d^{q-1}$, $c=d^{q^2-1}$, the three
nonconstant coefficients of the triple product are
$-a\Tr(d)/d$, $a^{q+1}\Tr(d)/d^q$ and $-a^N b^q c^{q^2}=-1$.
Thus $[B_u]$ represents $x_u^{-1}$ and the relations hold.

Cancel inverse pairs, shorten $x_u x_v$ when $\Tr(v/u)=0$
using a triangle, and apply the inverse rule to $x_u^{-1}x_v^{-1}$
when $\Tr(u/v)=0$. For $u\ne v$, choose $w$ with
$\Tr(w/u)=\Tr(w/v)=0$ in projective coordinates. The triangles
beginning with $(u,w)$ and $(v,w)$ give
$x_a x_u=x_b x_v=x_w^{-1}$, whence $x_u x_v^{-1}=x_a^{-1}x_b$.
These moves decrease length or, at fixed length, the number of
positive letters preceding negative ones, counted in pairs. A terminal word consists of a
negative block followed by a positive block, either possibly empty.

Evaluate the resulting skew polynomial product on $E$ by letting
$\tau$ act as Frobenius. Then
\[
 \ker A_u=u^{-1}\F_q,\qquad \im A_u=u^{-1}\ker\Tr,\qquad
 B_u(z)=u^{-1}\Tr(uz).
\]
A nonempty positive block has rank two and the image of its first
letter, since $\ker A_u\cap\im A_v=0$ for each remaining adjacent
pair. At a junction $B_u A_v$ the planes $\ker B_u$ and $\im A_v$
differ as $u\ne v$ projectively, giving rank one and image
$u^{-1}\F_q$. A negative letter alone also has this rank and image.
Successive negative letters on the left preserve rank one, since
$\Tr(u/v)\ne0$ for consecutive $B_uB_v$. A word in the kernel
would have polynomial product in $\F_q[\tau^3]$, acting as a scalar
of rank zero or three. Thus its terminal word is empty.
\end{proof}

\begin{lemma}\label{pv:lem:bracket-spans}
For $a,b\in E$, the respective $\F_q$-spans of
$B(a,b)=ab^q-ba^q$ and $C(a,b)=ab^{q^2}-ba^q$ are $E$ and $\ker\Tr$.
\end{lemma}
\begin{proof}
If $t$ annihilates all $B(a,b)$ under the trace pairing, then
$(ta)^{q^2}=ta^q$ for all $a$, by varying $b$. Taking $a=1$ gives
$t\in\F_q$, and then $a\notin\F_q$ gives $t=0$. Each $C(a,b)$
has trace zero, and the values $C(a,1)=a-a^q$ fill $\ker\Tr$.
\end{proof}

\begin{proposition}\label{pv:prop:all-lower-bounds}
For $J=\Gamma_q$ or $L_q$ and every $n\ge1$, the map
\eqref{pv:eq:quotient-map} induces a surjection
\[
 C_n(J)/C_{n+1}(J)\twoheadrightarrow P_{q,n}/P_{q,n+1}\cong
 \begin{cases}
  (E,+),&3\nmid n,\\
  (E/\F_q,+),&3\mid n .
 \end{cases}
\]
In particular these elementary abelian quotients have dimensions
$3f,3f,2f$ periodically over $\F_p$.
\end{proposition}
\begin{proof}
The first coefficients $-u^{q-1}$ are the negatives of the
norm-one elements, so $\Gamma_q$ fills degree one by
Lemma~\ref{lem:norm-span}. In the associated graded ring the bracket is
\[
 [a\tau^r,b\tau]=(ab^{q^r}-ba^q)\tau^{r+1}.
\]
For $r\equiv1,2\pmod3$ use Lemma~\ref{pv:lem:bracket-spans},
bilinearity over $\F_q$, and $E=\F_q\oplus\ker\Tr$. For $3\mid r$
one $a\notin\F_q$ suffices, since $b(a-a^q)$ ranges over $E$.
Induction proves the assertion for $\Gamma_q$ and gives surjectivity
onto every truncation $P_q/P_{q,n+1}$. Theorem~\ref{pv:thm:types}
gives the same finite $p$-group images for $L_q$, proving the claim.
The dimensions agree with the local norm-one grading
in \cite[Section~4]{Ershov}.
\end{proof}

\begin{theorem}[Explicit class-three quotients]\label{pv:thm:q4-overview}\label{pv:prop:Qfactors}
Both $\Gamma_q$ and $L_q$ map onto the class-three group
\begin{equation}\label{pv:eq:Qorder}
 Q_q=P_q/P_{q,4},\qquad |Q_q|=q^8 .
\end{equation}
Its lower-central factors have orders $q^3,q^3,q^2$.
For $q=4$, the four words $[[x_0,x_1],x_j]$ with $0\le j\le3$
in the indexing below give a basis of $C_3(Q_4)\cong C_2^4$.
\end{theorem}
\begin{proof}
Write $F_j$ for the image of $P_{q,j}$ in $Q_q$. By
Proposition~\ref{pv:prop:all-lower-bounds}, $C_j(Q_q)$ fills
$F_j/F_{j+1}$, so descending induction gives
\begin{equation}\label{pv:eq:Qgrades}
 C_j(Q_q)=F_j\quad(1\le j\le4),\qquad
 (|F_1/F_2|,|F_2/F_3|,|F_3|)=(q^3,q^3,q^2).
\end{equation}
For $q=4$ take $E=\F_2[\alpha]/(\alpha^6+\alpha+1)$.
The defining polynomial has no root in $\F_2$ and remainders
$X,X^2+X,X^2+1$ modulo the irreducible quadratic and two irreducible
cubics. Since $\alpha^9=\alpha^3+\alpha^4$ and
$\omega=\alpha^{21}=1+\alpha+\alpha^3+\alpha^4+\alpha^5$,
$\alpha$ has order $63$. Index $x_i=x_{\alpha^i}$ modulo $21$.
The relations are $x_i x_{i+d}x_{i+5d}=1$ with
\begin{equation}\label{pv:eq:D4}
 d\in\mathcal D=\{3,6,7,12,14\}\subset\Z/21\Z .
\end{equation}
Indeed $\Tr(\alpha^3)=0$ by direct reduction and
$\Tr(\alpha^7)=\alpha^7(1+\omega+\omega^2)=0$. Squaring supplies
the other three points of the trace-zero line. Negating indices
gives the convention of \cite[Example~2.7 and Proposition~2.8]{Jones}.

From $x_i\mapsto[1+\alpha^{3i}\tau]$ the degree-three coefficients
$C(B(1,\alpha^3),\alpha^{3j})$ of the four commutators are, in order,
\[
 1+\alpha^2,\quad 1+\alpha^4,\quad
 1+\alpha+\alpha^2+\alpha^4,\quad 1+\alpha^2+\alpha^3.
\]
The coefficients of $\alpha,\alpha^3,\alpha^2,\alpha^4$ successively
show independence over $\F_2$. All four lie in $\ker\Tr$, so they
remain independent modulo $\F_4$.
\end{proof}

\subsection{The two series of the Peyerimhoff--Vdovina group}

For $q=2$ choose $v\in\F_8$ with $v^3=v+1$. The trace-zero
points are $v,v^2,v^4$. Writing $x_i=x_{v^i}$ gives
\begin{equation}\label{pv:eq:Gamma}
 \Gamma_2=\langle x_0,\ldots,x_6\mid x_i x_{i+1}x_{i+3}=1
 \quad(i\bmod7)\rangle .
\end{equation}
By \cite[Sections~1--2]{PV}, the subgroup generated by $a=x_0$,
$b=x_1$ has index two and presentation
\begin{equation}\label{pv:eq:G}
 \begin{aligned}
 G&=\langle a,b\mid r_1,r_2,r_3\rangle,\qquad r_1=(ba)^3b^{-3}a^{-3},\\
 r_2&=ba^{-1}b^{-1}a^{-3}b^2a^{-1}bab,\qquad
 r_3=b^3a^{-1}baba^2b^2aba .
 \end{aligned}
\end{equation}
Restricting the type map gives
\begin{equation}\label{pv:eq:chi}
 \chi_3:G\to\Z/3\Z,\qquad \chi_3(a)=\chi_3(b)=1,\qquad
 K=\ker\chi_3=G\cap L_2 .
\end{equation}
Write $\gamma_i=\gamma_i(G)=C_{i+1}(G)$ and
$\lambda_i=\lambda_i^{(2)}(G)$. Let $N_i=G\cap H_i$, where
$H_i$ consists of the infinite block unitriangular matrices of
\cite{PV} with the first $i$ upper block diagonals zero. Thus
$\lambda_i\subseteq N_i$ by the commutator and square rules for
the block filtration.

\begin{theorem}\label{pv:thm:overview}\label{pv:cor:kernel-chi}
\begin{enumerate}[label=\textup{(\roman*)}]
\item The inclusions $K<G$ and $\gamma_i<\lambda_i$ for $i\ge2$
are pro-$2$ Grothendieck pairs of index three. Moreover
$\chi(G)=2$, $\chi(K)=6$, and for $i\ge2$
\[
 \gamma_i=\lambda_i^{(2)}(K)=K\cap\lambda_i,\qquad
 \gamma_i/\gamma_{i+1}\xrightarrow{\ \simeq\ }
 \lambda_i/\lambda_{i+1}
\]
by inclusion.
\item The elementary abelian congruence factors have dimensions
\begin{equation}\label{pv:eq:congruence-ranks}
 \dim_{\F_2}N_i/N_{i+1}=
 \begin{cases}
 2,&i=0\text{ or }i\equiv2\pmod3,\\
 3,&i\ge1,\ i\equiv0,1\pmod3 .
 \end{cases}
\end{equation}
\end{enumerate}
\end{theorem}
Part~\textup{(i)} proves the graded-series comparison in
\cite[Conjecture~1]{PV}. In both types of pair the quotient
$C_3$ detects the inclusion on full profinite completions.

\begin{lemma}\label{pv:lem:elementary}
For every $i\ge1$, $\gamma_i/\gamma_{i+1}$ is a finite elementary
abelian $2$-group, with $\gamma_1/\gamma_2\cong C_2$.
\end{lemma}
\begin{proof}
In $G/\gamma_2$, put $c=[b,a]$. Collecting by $ba=abc$ with
$c$ central gives
\begin{equation}\label{pv:eq:collected}
 r_1=c^6,\qquad r_2=a^{-4}b^4,\qquad r_3=a^4b^8c^{26}.
\end{equation}
Commuting $r_2$ with $a$ gives $c^4=1$, whence
\begin{equation}\label{pv:eq:class2}
 c^2=1,\qquad b^4=a^4,\qquad a^{12}=1 .
\end{equation}
The class of $c$ is nonzero, since the images of $a,b$ in
\eqref{pv:eq:quotient-map} have bracket coefficient $v-v^2\ne0$
in degree two whereas $\gamma_2$ has degree at least three.
The lower-central Lie ring in degrees at least two is generated
by repeated brackets of the class of $c$ with $a,b$, giving the
assertion by bilinearity.
\end{proof}

\begin{proposition}\label{pv:prop:series}
For $i\ge2$, $\lambda_i/\gamma_i$ is central of order three in
$G/\gamma_i$, and
\begin{equation}\label{pv:eq:intersection}
 \gamma_i\cap\lambda_{i+1}=\gamma_{i+1},\qquad
 \lambda_i=\gamma_i\lambda_{i+1}.
\end{equation}
\end{proposition}
\begin{proof}
In $G/\gamma_2$ the image of $\lambda_1$ is central, generated
by $a^2,b^2,c$. Hence by \eqref{pv:eq:class2} and \eqref{pv:eq:chi}
\begin{equation}\label{pv:eq:base-index}
 \lambda_2/\gamma_2=\langle a^4\gamma_2\rangle\cong C_3.
\end{equation}
Assume centrality and order three at $i$. Then
$A=\lambda_i/\gamma_{i+1}$ is a central extension of $C_3$ by
$W=\gamma_i/\gamma_{i+1}$, so it is abelian and splits as
$W\times T$ with $|T|=3$ by Lemma~\ref{pv:lem:elementary}.
Conjugation fixes $W$ pointwise and fixes the characteristic
subgroup $T$ pointwise by its action on $A/W$.
Thus $\lambda_{i+1}/\gamma_{i+1}=A^2=T$ is central of order
three. The two direct factors give \eqref{pv:eq:intersection}.
\end{proof}

\begin{proof}[Proof of Theorem~\ref{pv:thm:overview}\textup{(i)}]
Apply Lemma~\ref{lem:open-pair} to $L_2<\Gamma_2$ with $V=G$.
This gives the pair $K<G$, and Theorem~\ref{pv:thm:types} gives
the Euler characteristics by multiplicativity. As squaring preserves
$C_3$, each $\lambda_i$ maps onto $C_3$ under $\chi_3$. Thus
$K\cap\lambda_i=\gamma_i$ for $i\ge2$ by the index calculation.
The pro-$2$ isomorphism for $K<G$ identifies the lower exponent-$2$
quotients, so $K\cap\lambda_i=\lambda_i^{(2)}(K)$.
Apply Lemma~\ref{lem:open-pair} again with $V=\lambda_i$.
The graded isomorphism follows from \eqref{pv:eq:intersection}.
\end{proof}

\begin{corollary}\label{pv:cor:pronilpotent}
For every $i\ge2$ the type map and projection induce
\[
 G/\gamma_i\cong C_3\times G/\lambda_i,\qquad
 \widehat G_{\mathrm{nil}}\cong C_3\times\widehat G_2.
\]
\end{corollary}
\begin{proof}
The joint map has kernel $K\cap\lambda_i$ and is onto since
$\chi_3(\lambda_i)=C_3$. Take inverse limits using cofinality of
the two series for finite nilpotent and finite $2$-group quotients,
respectively.
\end{proof}

\subsection{Exact ranks in the matrix filtration}

The matrices of \cite{PV} act by conjugation in the cyclic algebra
of \cite[Sections~3 and~10]{LSV}, with $x_j=b_j^{-1}$ in the latter
notation. Over $\F_2(y)$ the algebra has relations $v^3=v+1$,
$z^3=1+y$, $zv=v^2z$ and ordered basis
\begin{equation}\label{pv:eq:basis}
 (1,v,v^2,\ z,vz,v^2z,\ z^2,vz^2,v^2z^2).
\end{equation}
Complete at $s=y^{-1}=0$. With $E=\F_8$, $\pi=z^{-1}$, we have
$\pi^3=s/(1+s)$ and $\pi u=u^4\pi$ for $u\in E$. Thus the
completion is the skew Laurent division algebra with valuation
\begin{equation}\label{pv:eq:valuation}
 w\left(\sum_{r=0}^2f_r(s)z^r\right)
 =\min_r\{3\operatorname{ord}_s f_r-r\},\qquad f_r\in E((s)).
\end{equation}
The three candidate valuations are distinct modulo three. The graded
ring and its centre are
\begin{equation}\label{pv:eq:graded-ring}
 \mathcal R=E[\tau,\tau^{-1};\sigma],\quad \sigma(u)=u^4,\quad
 Z(\mathcal R)=\F_2[\tau^3,\tau^{-3}],
\end{equation}
where $\tau$ denotes the degree-one symbol of $\pi$. Here the
matrix convention uses the inverse of the Frobenius in
\eqref{pv:eq:quotient-map} at $q=2$.

In block row $r$ and column $c$, numbered $0,1,2$, a term
$s^\ell B$ changes valuation by
\begin{equation}\label{pv:eq:block-shift}
 3\ell+c-r .
\end{equation}
This is exactly the upper diagonal number in the infinite block
Toeplitz matrix. Testing on the basis \eqref{pv:eq:basis} and its
scalar multiples, with $m=i+1$, gives
\begin{equation}\label{pv:eq:shift-criterion}
 g\in N_i\quad\Longleftrightarrow\quad
 w(g(u)-u)\ge w(u)+m\quad\text{for every }u
 \text{ in the completed algebra}.
\end{equation}
Thus the degree-$m$ part of $g-\mathrm{id}$ induces an additive
map on $\mathcal R$. It is a derivation because in expanding
$g(uv)-uv$ the product of the differences has shift at least
$2m>m$. It kills the graded centre since conjugation fixes the
centre pointwise. Composition adds these leading parts, and the
leading part vanishes exactly on $N_{i+1}$. This gives
\begin{equation}\label{pv:eq:derivation-inclusion}
 N_i/N_{i+1}\hookrightarrow
 \operatorname{Der}_{Z(\mathcal R)}(\mathcal R)_m .
\end{equation}

\begin{lemma}\label{pv:lem:derivations}
Every such homogeneous derivation is inner. The dimension over
$\F_2$ is three for $3\nmid m$ and two for $3\mid m$.
\end{lemma}
\begin{proof}
Write $\delta(u)=d(u)\tau^m$ on $E$ and
$\delta(\tau)=b\tau^{m+1}$. For $3\nmid m$, differentiating
$uv=vu$ gives
$d(u)(\sigma^m(v)-v)=d(v)(\sigma^m(u)-u)$.
Choosing $v$ moved by $\sigma^m$ shows that subtracting a unique
$\operatorname{ad}(c\tau^m)$ kills $d$. The remaining derivation
applied to $\tau u=\sigma(u)\tau$ forces its coefficient $b$ to
vanish, since $\sigma^{m+1}\ne\sigma$.
For $3\mid m$, $d$ is an ordinary derivation of a finite field,
hence zero. Then $\delta(\tau^3)=0$ requires $\Tr(b)=0$, so
$b=c-\sigma(c)$ and $\delta=\operatorname{ad}(c\tau^m)$ with
$c$ determined modulo $\F_2$.
\end{proof}

\begin{proof}[Proof of Theorem~\ref{pv:thm:overview}\textup{(ii)}]
For $i\ge1$, \eqref{pv:eq:derivation-inclusion} and
Lemma~\ref{pv:lem:derivations} give the stated upper bounds.
The leading coefficients of $\lambda_i$ computed in
\cite[Theorem~2 and Remark~2.2]{PV} attain them. They span a
space of dimension three for $i\ge1$ with $i\equiv0,1\bmod3$
and two for $i\equiv2\bmod3$. At $i=0$ the same reference gives
$[G:N_1]=4$.
\end{proof}

\begin{corollary}\label{pv:cor:indices}
The bounds in \cite[Corollary~2.3]{PV} are exact. Summing the
dimensions in \eqref{pv:eq:congruence-ranks} gives
\begin{equation}\label{pv:eq:exact-indices}
 [G:N_1]=4,\quad [G:N_2]=32,\quad
 [G:N_{3r+j}]=2^{8r-1+3j}\quad(r\ge1,\ 0\le j\le2).
\end{equation}
\end{corollary}

\begin{corollary}\label{pv:cor:small-depth}
One has $\lambda_i=N_i$ for $1\le i\le4$.
\end{corollary}
\begin{proof}
The exponent sums in \eqref{pv:eq:collected} give
\begin{equation}\label{pv:eq:Gab}
 G^{\ab}\cong C_4\times C_{12}.
\end{equation}
Hence $[G:\lambda_1]=4$ and $[G:\lambda_2]=48\cdot2/3=32$
by Lemma~\ref{pv:lem:elementary} and \eqref{pv:eq:base-index}.
In weights three and four, the lower-central factors are generated
respectively by $[c,a],[c,b]$ and $[c,a,a],[c,a,b],[c,b,b]$,
using Jacobi for the mixed bracket. By Theorem~\ref{pv:thm:overview}\textup{(i)} the next
two $\lambda$-factors have orders at most $4,8$, respectively.
Thus $[G:\lambda_3]\le128$ and $[G:\lambda_4]\le1024$.
All four bounds are attained by \eqref{pv:eq:exact-indices}
since $\lambda_i\subseteq N_i$.
\end{proof}

\begin{proposition}\label{pv:prop:congruence-completion}
In the congruence completion $P_G=\varprojlim G/N_j$,
\[
 N_i=\lambda_iN_j\quad(j>i\ge0),\qquad
 \lambda_i(P_G)=\overline{\lambda_i}=\overline{N_i}.
\]
\end{proposition}
\begin{proof}
The leading coefficients above give $N_i=\lambda_i N_{i+1}$.
Iteration proves the first equality. Passing to the limit gives
the closure identity, and continuity of commutators and squaring
identifies the closed series of $P_G$ with the closures of the
series of its dense subgroup $G$.
\end{proof}

\section{Marked splitting epimorphisms of \texorpdfstring{pro-$p$}{pro-p} surface groups}
\label{sec:splitting-epimorphisms}

Problem~35 of the Madrid list \cite[p.~4]{MadridWorkshop} asks
whether source automorphisms act transitively on continuous
surjections
\[
 \varphi:S=\widehat{\pi_1(\Sigma_g)}_p\twoheadrightarrow A\times B,
 \qquad A=B=F_g^{(p)},
\]
where $\Sigma_g$ is a closed orientable surface of genus $g$
and each factor is free pro-$p$ of rank $g$. Write $\mathcal E_g$ for these surjections
onto the whole product. The marking fixes the factors and ordered
bases $(a_i)$ and $(b_i)$. We take $g\ge1$ and any prime $p$.
In pro-$p$ groups all maps are continuous and all generated
subgroups are closed.

\begin{theorem}[Classification of marked splitting epimorphisms]
\label{split:classification}
Each $\varphi\in\mathcal E_g$ has a matrix $M_\varphi\in\GL_g(\Zp)$.
Every invertible matrix occurs, and
\[
 \varphi=\psi\circ\alpha\text{ for some }\alpha\in\Aut(S)
 \quad\Longleftrightarrow\quad
 M_\varphi=uM_\psi\text{ for some }u\in\Zp^\times .
\]
Thus
\begin{equation}\label{split:projective-orbits}
 \mathcal E_g/\Aut(S)\cong
 \GL_g(\Zp)/(\Zp^\times I_g)=\PGL_g(\Zp).
\end{equation}
The source action is transitive exactly for $g=1$. Allowing
automorphisms of one target factor gives transitivity in every genus.
\end{theorem}

This is a pro-p analogue of Poincare Conjecture,
solved by Perelman, see the discussion in \cite{KV}.

\subsection{The mixed relation module}
Let $F$ be free pro-$p$ on $x_1,\ldots,x_g,y_1,\ldots,y_g$ and put
\[
 r=\prod_i[x_i,y_i],\qquad R_0=\normal{r},\qquad
 \pi:F\twoheadrightarrow S=F/R_0 .
\]
Define $q:F\twoheadrightarrow A\times B$ by $x_i\mapsto(a_i,1)$,
$y_i\mapsto(1,b_i)$. Its kernel $K$ contains $R_0$, so $q$
induces the standard splitting $\varphi_0$.

\begin{lemma}[Mixed relation module]\label{split:mixed-module}
The mixed commutators $[x_i,y_j]$ normally generate $K$.
The natural map
\[
 K/[K,F]\longrightarrow C_2(F)/C_3(F)
       \cong\bigwedge\nolimits^2 F^{\ab}
\]
identifies its domain with the free $\Zp$-module on $x_i\wedge y_j$.
\end{lemma}
\begin{proof}
Imposing these commutators presents $A\times B$, so their classes
generate $K/[K,F]$. Modulo $C_3(F)$ commutation is alternating and
bilinear on $F^{\ab}$. Each basic commutator is detected separately
by sending the chosen pair to $I+E_{12},I+E_{23}$ in
$\operatorname{UT}_3(\Zp)$ and the other generators to $I$.
Its image $I+E_{13}$ has infinite order. This proves the exterior
square identification and the independence of the mixed classes,
also for $p=2$.
\end{proof}

Lift $\varphi\pi$ through $q$ to $L_\varphi:F\to F$. Since $q$
and $\varphi\pi$ induce isomorphisms on Frattini quotients of
dimension $2g$, the basis criterion makes $L_\varphi$ an automorphism
\cite{RibesZalesskii}. Define
\begin{equation}\label{split:matrix-definition}
 L_\varphi(r)\bmod[K,F]
    =\sum_{i,j}(M_\varphi)_{ij}\,x_i\wedge y_j .
\end{equation}
Generator lifts differ by elements of $K$, central modulo $[K,F]$.
Thus the matrix is independent of the lift. In column coordinates
ordered first by the $x_i$ and then by the $y_i$, let $T_\varphi$
be the matrix of $L_\varphi^{\ab}$, equivalently of $\varphi^{\ab}$.
Transforming the bivector $\sum_i x_i\wedge y_i$ gives
\begin{equation}\label{split:alternating-matrix}
 J=\begin{pmatrix}0&I_g\\-I_g&0\end{pmatrix},\qquad
 T_\varphi JT_\varphi^t=
 \begin{pmatrix}0&M_\varphi\\-M_\varphi^t&0\end{pmatrix}.
\end{equation}
In particular $M_\varphi$ is invertible.

Likewise $R_0/[R_0,F]\cong\Zp$ since its generator $r$ maps to
the primitive bivector above. Each $\alpha\in\Aut(S)$ lifts through
$\pi$ to an automorphism of $F$ by the same basis criterion.
The lift preserves $R_0$ and acts on $R_0/[R_0,F]$ by a unit
$u(\alpha)$ independent of the lift, again by centrality.
Composing lifts and using $L_\psi([R_0,F])\le[K,F]$ gives
\begin{equation}\label{split:necessary-scalar}
 M_{\psi\circ\alpha}=u(\alpha)M_\psi .
\end{equation}

\subsection{Lifting the matrix equality}
\begin{lemma}[Relative correction]\label{split:relative-correction}
Let $(X_i,Y_i)_{i=1}^g$ be a free pro-$p$ basis of $F$. If
$W\in K$ and $\prod_i[X_i,Y_i]\equiv W\bmod [K,F]$, there is a
free pro-$p$ basis $(X_i',Y_i')$ with the same respective images
under $q$ and $\prod_i[X_i',Y_i']=W$.
\end{lemma}
\begin{proof}
Set $K_1=K$, $K_{n+1}=[K_n,F]$. Modulo $K_{n+2}$, each
$[d,f]$ with $d\in K_n$ and $f\in F$ is central, so it depends
multiplicatively on each variable. In particular
\begin{equation}\label{split:relative-identities}
 [K_n,K_n]\le[K_n,[F,F]]\le K_{n+2},
\end{equation}
since $K\le[F,F]$. For $d_i,e_i\in K_n$ it follows that
\begin{equation}\label{split:correction-formula}
 \prod_i[d_iX_i,e_iY_i]\equiv
 \left(\prod_i[d_i,Y_i][X_i,e_i]\right)
 \prod_i[X_i,Y_i]\pmod{K_{n+2}} .
\end{equation}
The parenthesized product defines a continuous homomorphism
$K_n^{2g}\to K_{n+1}/K_{n+2}$. Its compact image contains all
commutators of $K_n$ with the basis elements and hence is the
whole quotient. If $V=\prod_i[X_i,Y_i]$ agrees with $W$ modulo
$K_{n+1}$, choose the correction $WV^{-1}\bmod K_{n+2}$. The new
product agrees with $W$ modulo $K_{n+2}$. The tuple retains its images under
$q$ and modulo $\Phi(F)$, so it remains a basis.

Starting at $n=1$, iterate. Since $K_n\le C_{n+1}(F)$, the
corrections and errors eventually vanish in each finite quotient
of $F$ by nilpotence. The tuples converge to a basis with unchanged
Frattini and $q$-images, and continuity gives the asserted equality.
\end{proof}

\begin{proof}[Proof of Theorem~\ref{split:classification}]
Necessity is \eqref{split:necessary-scalar}. If $M_\varphi=uM_\psi$,
apply Lemma~\ref{split:relative-correction} to the basis
$L_\varphi(x_i),L_\varphi(y_i)$ and $W=L_\psi(r)^u$.
The required congruence is \eqref{split:matrix-definition}.
The corrected automorphism $L$ satisfies
$qL=\varphi\pi$ and $L(r)=L_\psi(r)^u$. Thus $L_\psi^{-1}L$
sends $r$ to $r^u$, which generates the same closed procyclic
subgroup. It preserves $R_0$ and induces $\alpha\in\Aut(S)$
with $\psi\alpha=\varphi$ and $u(\alpha)=u$.

Each $P\in\GL_g(\Zp)$ lifts to $\beta\in\Aut(A)$ by lifting the
columns to $A$ and applying the basis criterion. By
\eqref{split:alternating-matrix},
\begin{equation}\label{split:target-action}
 M_{(\beta\times\mathrm{id})\circ\varphi}=P M_\varphi .
\end{equation}
Changing both bases acts by $M\mapsto PMQ^t$ for the respective
abelianization matrices $P,Q$. Since $M_{\varphi_0}=I_g$, all
matrices occur and allowing either target action gives one orbit.
This proves \eqref{split:projective-orbits} and settles Problem~35.
\end{proof}

\subsection{Orientation, finite quotients and Grothendieck pairs}

\begin{corollary}[Fixed orientation]\label{split:oriented}
For $\Aut^+(S)=\ker u$ one has
$\mathcal E_g/\Aut^+(S)\cong\GL_g(\Zp)$.
\end{corollary}
\begin{proof}
Use \eqref{split:necessary-scalar} and the converse with $u=1$.
\end{proof}

The matrix records cup products. With $D=\Z/p^n\Z$ as trivial
coefficients, the five-term sequence identifies
$H^2(S,D)$ with $\Hom(R_0/[R_0,F],D)$, since $F$ is free pro-$p$
and every character of $F$ kills $R_0$. Choose the sign corresponding
to evaluation of a lifted relator in a central extension. For
characters $h,k$, the cocycle $h(s)k(t)$ gives on $r$ the value
$\sum_i(h(x_i)k(y_i)-h(y_i)k(x_i))$, by multiplication in the
extension. Passing to inverse limits gives the surface form $J$
with orientation $\omega\in H^2(S,\Zp)$ dual to $r$. Hence
$\alpha^*\omega=u(\alpha)\omega$ and
\begin{equation}\label{split:cup-matrix}
 \varphi^*a_i^*\smile\varphi^*b_j^*=(M_\varphi)_{ij}\omega ,
\end{equation}
where $a_i^*,b_j^*$ are the dual characters.
By \eqref{split:alternating-matrix} the two factors give
complementary Lagrangian direct summands of $H^1(S,\Zp)$.

\begin{corollary}[Number of orbits and finite detection]
\label{split:finite-detection}
For $g\ge2$ there are $2^{\aleph_0}$ marked orbits. Two matrices
represent the same orbit precisely when they are unit-scalar
multiples modulo $p^n$ for every $n\ge1$.
\end{corollary}
\begin{proof}
The matrices $I_g+zE_{21}$ for $z\in\Zp$ are pairwise distinct
up to scalars by their diagonal entries, giving the lower bound.
The set of all $g\times g$ matrices has the same cardinality.
If $M,N$ agree projectively at every level, the nonempty compact
sets $\{u\in\Zp^\times:M\equiv uN\bmod p^n\}$ are nested, so some
unit works at all levels. The converse is immediate.
By \eqref{split:alternating-matrix} the finite test uses only the
marked abelianized maps and the surface pairing modulo $p^n$.
\end{proof}

For $g=1$ the source and target are both $\Zp^2$, so every
epimorphism is an isomorphism. In genus zero both groups are trivial.

\begin{corollary}[Grothendieck pairs of targets]
\label{split:grothendieck-targets}
For $g\ge3$ there are infinitely many pairwise nonisomorphic
finitely generated subgroups $P<F_g\times F_g$ of infinite index
such that at every prime $p$ the marked source orbits of
$S\twoheadrightarrow\widehat P_p$ are parametrized by $\PGL_g(\Zp)$,
with the marking induced by inclusion.
\end{corollary}
\begin{proof}
For the discrete free group $F_g$, Bridson--Grunewald
\cite[Proposition~9.2]{BridsonGrunewald2004} construct such
subgroups with $\widehat P\xrightarrow{\sim}\widehat{F_g\times F_g}$.
Taking maximal pro-$p$ quotients gives
$\widehat P_p\xrightarrow{\sim} A\times B$.
Postcomposition identifies the two epimorphism sets equivariantly
under $\Aut(S)$, so Theorem~\ref{split:classification} applies.
\end{proof}

\appendix
\section{The pronilpotent completion at \texorpdfstring{$q=3$}{q=3}}
\label{app:p3}
We return to the two-tree lattice $\Gamma$ of \eqref{eq:p3-relators}.

Let
\[
 Q_{16}=\langle r,s\mid r^8=1,\ s^2=r^4,\ s^{-1}rs=r^{-1}\rangle.
\]
The assignment $x\mapsto s$, $y\mapsto s^{-1}r$ is onto and kills
both relators. Writing $z=r^4$, we have
$x^2=y^2=z$, $z^2=1$, and $(xy)^4=z$, and substitution gives
$r_x=z(yx)^4=1$, $r_y=z(xy)^4=1$.

\begin{proposition}\label{prop:p3-pro2}
The full pro-$2$ completion of $\Gamma$ is $Q_{16}$.
\end{proposition}
\begin{proof}
Let $F$ be free pro-$2$ on $x,y$, let $R$ be normally generated
by $r_x,r_y$, and let $K=\ker(F\to Q_{16})$.
The quaternion group has the two-relator presentation
\[
 Q_{16}=\langle x,y\mid x^2y^2,\ x^2(xy)^{-4}\rangle.
\]
Indeed, setting $r=xy,s=x$ gives $s^{-1}rs=r^{-1}$ and
$s^2=r^4$, and these imply $r^8=1$.
Consequently $K/\overline{K^2[K,F]}$ has dimension at most two
over $\mathbb F_2$. Abelianization gives a surjection from it onto
$2\mathbb Z_2^2/4\mathbb Z_2^2$, since
$(Q_{16})_{\ab}=C_2^2$.
This is an isomorphism, and the exponent-sum vectors of $r_x,r_y$
give a basis. Thus
\[
 K=\overline{R K^2[K,F]}.
\]
A nonzero finite image of $K/R$ would have a nonzero quotient
central of order two in a suitable finite $2$-group quotient of
$F/R$. Its squares and commutators with the ambient group vanish,
contradicting the displayed equality. Hence $R=K$.
\end{proof}

By Section~\ref{sec:odd-local-four}, the pro-$3$ completion is $U(3)$.
For every prime $\ell>3$ the pro-$\ell$ completion is trivial,
because $\Gamma_{\ab}=C_6^2$ and every nontrivial finite
$\ell$-group has a nontrivial abelian $\ell$-quotient.
It follows that
\[
 \widehat\Gamma_{\mathrm{nil}}=Q_{16}\times U(3).
\]
Every ordinary lower central factor is finite of exponent dividing
six, since it is a quotient of a tensor power of $\Gamma_{\ab}$.
Writing $\gamma_n=C_{n+1}$, the exact finite nilpotent quotients are
\[
 \Gamma/\gamma_n(\Gamma)\cong
 (Q_{16}/\gamma_n(Q_{16}))\times(U(3)/U_{n+1})
 \qquad(n\ge1).
\]
Each factor is the maximal quotient of nilpotency class at most
$n$ of the corresponding pro-prime completion. Coprime orders
give joint surjectivity. Since the ordinary series of $Q_{16}$ is
$Q_{16},\langle r^2\rangle,\langle r^4\rangle,1$, the successive
ordinary factors of $\Gamma$, starting at $n=0$, are
\[
 C_6^2,\quad C_6,\quad C_2\times C_3^2,\quad
 C_3,\quad C_3^2,\quad C_3,\quad C_3^2,\ldots.
\]
If $\rho_2:\Gamma\to Q_{16}$ is the preceding quotient and
$N_n=\Gamma\cap U_{n+1}$, then
\[
 \gamma_n(\Gamma)=
 N_n\cap\rho_2^{-1}(\gamma_n(Q_{16})).
\]
For $n\ge3$ this is $N_n\cap\ker\rho_2$.

\section{Reproducible finite calculations}\label{app:certificates}
The archive includes the programs, their outputs and the commands
for reproducing them with Python and SymPy.
\begin{itemize}
\item \path{ijac_odd_scan.py} constructs the square presentations.
\path{ijac_class4.py} computes the $137$ sets of valuations
\eqref{eq:ijac-smith-target} recorded in
\path{ijac_prime_class4_results.json}. For $28$ pairs
\path{ijac_class4_audit.py} also evaluates the logarithms via
associative exponential and multiplication through degree four
and computes integer Smith forms after clearing denominators
prime to $p$.
\item \path{q5_profinite_classification_certificate.py} computes
the Smith diagonals and scaling orbits of all eleven sets of
at least two colours in Theorem~\ref{thm:q5-relative-full-rigidity}.
\item \path{cover_checks.py} verifies the three character calculations
of Proposition~\ref{prop:p3-parity} and checks \eqref{pv:eq:character}
for all prime powers $q\le31$ of characteristic different from three.
The proof of Theorem~\ref{pv:thm:types} holds for all such characteristics
without a bound on $q$.
\item \path{PV_p3_certificate.py} checks the presentation,
eliminations and quaternion quotient in Appendix~\ref{app:p3}.
The script \path{PV_q4_certificate.py} checks all $105$ triangle
relations, the three factor ranks and the four commutators in
Theorem~\ref{pv:thm:q4-overview}.
\end{itemize}

\section*{Acknowledgements}
We used ChatGPT for literature search and editing.
\vspace{\baselineskip}


\begin{thebibliography}{99}
\raggedright
\setlength{\itemsep}{3pt}

\bibitem{Aka2012}
M.~Aka,
\emph{Arithmetic groups with isomorphic finite quotients},
Journal of Algebra \textbf{352} (2012), 322--340.
\href{https://doi.org/10.1016/j.jalgebra.2011.10.033}
{doi:10.1016/j.jalgebra.2011.10.033}.

\bibitem{BridsonGrunewald2004}
M.~R.~Bridson and F.~J.~Grunewald,
\emph{Grothendieck's problems concerning profinite completions and
representations of groups},
Annals of Mathematics (2) \textbf{160} (2004), no.~1, 359--373.
\href{https://doi.org/10.4007/annals.2004.160.359}
{doi:10.4007/annals.2004.160.359}.

\bibitem{BridsonPiwek}
M.~R.~Bridson and P.~Piwek,
\emph{Profinite rigidity for free-by-cyclic groups with centre},
Journal of the London Mathematical Society (2)
\textbf{111} (2025), no.~6, article e70181, 28~pp.
\href{https://doi.org/10.1112/jlms.70181}
{doi:10.1112/jlms.70181}.

\bibitem{CMSZ}
D.~I.~Cartwright, A.~M.~Mantero, T.~Steger, and A.~Zappa,
\emph{Groups acting simply transitively on the vertices of a
building of type $\widetilde A_2$, I},
Geometriae Dedicata \textbf{47} (1993), 143--166.
\href{https://doi.org/10.1007/BF01266617}
{doi:10.1007/BF01266617}.

\bibitem{DDMS}
J.~D.~Dixon, M.~P.~F.~du~Sautoy, A.~Mann, and D.~Segal,
\emph{Analytic Pro-$p$ Groups}, second edition,
Cambridge Studies in Advanced Mathematics, Vol.~61,
Cambridge University Press, Cambridge, 1999.
\href{https://doi.org/10.1017/CBO9780511470882}
{doi:10.1017/CBO9780511470882}.

\bibitem{Ershov}
M.~Ershov,
\emph{Finite presentability of $\operatorname{SL}_1(D)$},
Israel Journal of Mathematics \textbf{158} (2007), 297--347.
\href{https://doi.org/10.1007/s11856-007-0015-9}
{doi:10.1007/s11856-007-0015-9}.
\href{https://m-ershov.github.io/Research/sl_1D.pdf}{Author manuscript}.

\bibitem{Garaialde}
O.~Garaialde Oca\~na and J.~Gonz\'alez-S\'anchez,
\emph{Transporting cohomology in Lazard correspondence},
Journal of Algebra and Its Applications
\textbf{16} (2017), no.~6, article 1750119.
\href{https://doi.org/10.1142/S0219498817501195}
{doi:10.1142/S0219498817501195}.
\href{https://arxiv.org/abs/1405.4654}{arXiv:1405.4654}.

\bibitem{Goel}
D.~Goel,
\emph{Remeslennikov's (1976) conjecture proved; finite quotients
uniquely identify free groups},
preprint, Hexagon 2612.03296v2 (2026).
\url{https://hexagonmath.org/2612.03296v2}.

\bibitem{GoelSurface}
D.~Goel,
\emph{Finite quotients determine every closed surface group},
preprint, Hexagon 2612.04105v1 (2026).
\url{https://hexagonmath.org/2612.04105v1}.

\bibitem{Grothendieck}
A.~Grothendieck,
\emph{Repr\'esentations lin\'eaires et compactification profinie
des groupes discrets},
Manuscripta Mathematica \textbf{2} (1970), 375--396.

\bibitem{IIKM2026}
V.~Ionin, S.~O.~Ivanov, A.~Kuzminskiy and R.~Mikhailov,
\emph{Pronilpotent completions of groups and concordance theory},
preprint, arXiv:2612.34007v1 (2026), submitted 21 December 2026.
\url{https://arxiv.org/abs/2612.34007v1}.

\bibitem{JaikinLubotzky}
A.~Jaikin-Zapirain and A.~Lubotzky,
\emph{Some remarks on Grothendieck pairs},
Groups, Geometry, and Dynamics \textbf{19} (2025), no.~2, 597--616.
\href{https://doi.org/10.4171/GGD/889}{doi:10.4171/GGD/889}.

\bibitem{JaikinMorales}
A.~Jaikin-Zapirain and I.~Morales,
\emph{Prosolvable rigidity of surface groups},
Selecta Mathematica (N.S.) \textbf{31} (2025), article~86.
\href{https://doi.org/10.1007/s00029-025-01082-1}
{doi:10.1007/s00029-025-01082-1}.

\bibitem{Jones}
C. Jones,
\emph{Triangle presentations and tilting modules for
$\operatorname{SL}_{2k+1}$},
J. Comb. Algebra \textbf{5} (2021), no. 1, 59--92.
\href{https://doi.org/10.4171/JCA/50}{doi:10.4171/JCA/50}.

\bibitem{Kammeyer2021}
H.~Kammeyer,
\emph{Profinite commensurability of $S$-arithmetic groups},
Acta Arithmetica \textbf{197} (2021), no.~3, 311--330.
\href{https://doi.org/10.4064/aa200401-23-7}
{doi:10.4064/aa200401-23-7}.

\bibitem{KV2020}
O.~Kharlampovich and A.~Vdovina,
\emph{Beyond Serre's ``Trees'' in two directions:
$\Lambda$-trees and products of trees},
in \emph{Handbook of Group Actions}, Vol.~V,
L.~Ji, A.~Papadopoulos, and S.-T.~Yau (eds.),
Advanced Lectures in Mathematics, Vol.~48,
International Press, Somerville, MA, and Higher Education Press,
Beijing, 2020, pp.~179--222.
\href{https://arxiv.org/abs/1710.10306}{Author manuscript: arXiv:1710.10306}.

\bibitem{KV}
O.~Kharlampovich and A.~Vdovina,
\emph{Equations in Products of Free Groups and 3-Manifold Groups, I},
arXiv:2606.00335.
\bibitem{Lazard}
M.~Lazard,
\emph{Sur les groupes nilpotents et les anneaux de Lie},
Annales scientifiques de l'\'Ecole Normale Sup\'erieure (3)
\textbf{71} (1954), no.~2, 101--190.
\href{https://doi.org/10.24033/asens.1021}
{doi:10.24033/asens.1021}.

\bibitem{LSV}
A.~Lubotzky, B.~Samuels, and U.~Vishne,
\emph{Explicit constructions of Ramanujan complexes of type
$\widetilde A_d$},
European Journal of Combinatorics \textbf{26} (2005), no.~6, 965--993.
\href{https://doi.org/10.1016/j.ejc.2004.06.007}
{doi:10.1016/j.ejc.2004.06.007}.

\bibitem{LS2026}
A.~Lubotzky and M.~Shusterman,
\emph{Nonabelian free pro-$p$ groups are not linear of degree two},
preprint, arXiv:2612.34583v1 (2026), submitted 21 December 2026.
\url{https://arxiv.org/abs/2612.34583v1}.

\bibitem{Morales2024}
I.~Morales,
\emph{On the profinite rigidity of free and surface groups},
Mathematische Annalen \textbf{390} (2024), 1507--1540.
\href{https://doi.org/10.1007/s00208-023-02785-6}
{doi:10.1007/s00208-023-02785-6}.

\bibitem{MadridWorkshop}
Participants of the Profinite Rigidity workshop,
\emph{Profinite Rigidity: workshop problem list},
Madrid, 26--30 June 2023, pp.~1--4, Problem~35 on p.~4.
\url{https://www.icmat.es/RT/2023/GGTLDGT/week_3_problem_list.pdf}.

\bibitem{PV}
N.~Peyerimhoff and A.~Vdovina,
\emph{Cayley graph expanders and groups of finite width},
Journal of Pure and Applied Algebra \textbf{215} (2011), 2780--2788.
\href{https://doi.org/10.1016/j.jpaa.2011.03.018}
{doi:10.1016/j.jpaa.2011.03.018}.

\bibitem{PR}
G.~Prasad and M.~S.~Raghunathan,
\emph{Topological central extensions of $\operatorname{SL}_1(D)$},
Inventiones Mathematicae \textbf{92} (1988), no.~3, 645--689.
\href{https://doi.org/10.1007/BF01393751}
{doi:10.1007/BF01393751}.

\bibitem{RibesZalesskii}
L.~Ribes and P.~Zalesskii,
\emph{Profinite Groups}, second edition,
Ergebnisse der Mathematik und ihrer Grenzgebiete, 3.~Folge, Vol.~40,
Springer, Berlin, 2010.

\bibitem{RSV}
N.~Rungtanapirom, J.~Stix, and A.~Vdovina,
\emph{Infinite series of quaternionic 1-vertex cube complexes,
the doubling construction, and explicit cubical Ramanujan complexes},
International Journal of Algebra and Computation
\textbf{29} (2019), no.~6, 951--1007.
\href{https://doi.org/10.1142/S0218196719500371}
{doi:10.1142/S0218196719500371}.
\href{https://arxiv.org/abs/1808.03290}{arXiv:1808.03290}.
Theorem numbering in this paper refers to the published version.

\bibitem{SerreGC}
J.-P.~Serre,
\emph{Galois Cohomology},
translated from the French by P.~Ion,
Springer Monographs in Mathematics,
Springer-Verlag, Berlin, 1997.

\bibitem{TI}
 A. Tursunbaev and E. Ignatev, {\emph The strong parafree conjecture and the Baumslag–Mikhailov problem},
arXiv:2612.22867, 2026.


\bibitem{Voight2021}
J.~Voight,
\emph{Quaternion Algebras},
Graduate Texts in Mathematics, Vol.~288,
Springer, Cham, 2021.
\href{https://doi.org/10.1007/978-3-030-56694-4}
{doi:10.1007/978-3-030-56694-4}.

\bibitem{Witzel}
S. Witzel,
\emph{On panel-regular $\widetilde A_2$ lattices},
Geom. Dedicata \textbf{191} (2017), 85--135.
\href{https://doi.org/10.1007/s10711-017-0247-8}
{doi:10.1007/s10711-017-0247-8}.

\end{thebibliography}
\end{document}